\documentclass[12pt]{article}

\usepackage{graphicx}
\usepackage{amsmath,amssymb,amsthm,esint,dsfont,tikz,float,soul}
\usepackage[english]{babel}
\usepackage[margin=1in]{geometry}
\usepackage{setspace}
\usepackage{pgfplots}
\usepackage[colorlinks, pdfpagelabels, pdfstartview = FitH, bookmarksopen=true, bookmarksnumbered = true, linkcolor = black,plainpages = false, hypertexnames = false, citecolor = black]{hyperref}
\usepackage{mathrsfs}
\usepackage{halloweenmath} 
\usepackage[ruled,vlined]{algorithm2e}
\usepackage{subcaption}
\numberwithin{equation}{section}
\usepackage{listings}
\usepackage{xcolor}
\usepackage{makecell}
\usepackage{listings}
\usepackage{xcolor}
\usepackage{csquotes}

\usetikzlibrary{decorations.pathreplacing,calligraphy,patterns, math}

\usepackage{color}
\pgfplotsset{compat=1.18}

\newcommand{\frownarc}[1]{\!\!\!\smash{\begin{array}[b]{c}\frown\\[-2.3mm]{#1}\end{array}}\!\!\!}

\newcommand{\Per}{\mathcal{P}}
\newcommand{\R}{\mathbb{R}}

\newcommand{\dx}[1]{\; \mathrm{d} #1}

\newtheorem{theorem}{Theorem}[section]

\theoremstyle{definition}
\newtheorem{remark}[theorem]{Remark}

\title{A numerical approach for locally minimizing isoperimetric partitions}

\date{\today}

\usepackage[capitalise]{cleveref}
\usepackage{authblk}

\author[1]{Lia Bronsard\footnote{bronsard@mcmaster.ca }}
\author[2]{Matthieu Dolbeault\footnote{matthieu.dolbeault@univ-nantes.fr}}
\author[3]{Thanh Truc Huynh\footnote{truc.huynh@mail.utoronto.ca}}
\author[4,1]{Dominik Stantejsky\footnote{dominik.stantejsky@univ-lorraine.fr}}
\affil[1]{Department of Mathematics and Statistics, McMaster University, Hamilton, ON L8S 4L8 Canada}
\affil[2]{CNRS and Nantes Universit\'e, France}
\affil[3]{Department of Mathematics, University of Toronto, Toronto, ON M5S 2E4 Canada}
\affil[4]{Université de Lorraine, CNRS, IECL, F-54000 Nancy, France}

\begin{document}

\maketitle

\begin{abstract}
In this article we propose and study a numerical algorithm for $(N,M)-$isoperimetric partitioning problems with volume constraints. 
The algorithm is based on a total variation formulation to measure the perimeters of the sets, and an ADMM relaxation and FFT is used to formulate and solve the associated optimality conditions. 
We validate our method against known examples in 2D and 3D like the sphere and lens cluster, before examining numerically the convergence properties. 
Based on simulations, we present conjectures for minimizing configurations of the $(3,2)$, $(4,2)$ and $(5,1)$ clusters. 
Finally, we show how to adapt our numerical method to take into account anisotropy or weights in the perimeter, as well as adding a non-local term. \\ \linebreak
\textbf{Keywords:} Isoperimetric problem, partitioning problem, alternating direction method of multipliers, Fourier transform, anisotropic perimeter, weighted perimeter, non-local isoperimetric problem. \hfill\hfill
\linebreak
\textbf{MSC2020:} 
65K10, 
49Q20, 
49Q10, 
49M20. 
\end{abstract}

\tableofcontents

\section{Introduction}
The isoperimetric partitioning problem concerns the subdivision of a domain into disjoint regions, each with prescribed volume, so as to minimize the total perimeter. This generalizes the classical isoperimetric problem, which seeks the shape of a given area with minimal perimeter, to settings with multiple regions. The complete partition is called a cluster, with interfaces denoting the boundaries between regions. We refer to these regions as chambers. The isoperimetric partitioning problem with more than one infinite chamber was first treated in \cite{ABV}, inspired by earlier work on tri-block copolymer \cite{AlaBroLuWan25}. We use the $(N,M)$-cluster notation introduced in~\cite{ABV}, where a cluster consists of $N$ chambers with finite prescribed volumes and $M$ chambers with infinite volume. 

The shape of locally minimizing clusters as introduced in~\cite{ABV} is known only for certain $(N,M)$-clusters. For the standard double bubble problem in the plane, namely the $(2,1)$ cluster problem, the minimizer consists of two chambers bounded by circular arcs meeting at $120^\circ$ angles \cite{FABHZ}. In \cite{ABV} the lens cluster was established as the unique local minimizer for the $(1,2)$ problem, in which a single unit-area chamber (the vesica piscis) is enclosed between two half-planes meeting at $120^\circ$ triple junctions. For other classical clusters with a single unbounded region ($M=1$), significant progress has been made. Indeed, the geometry of soap bubbles has been well studied and Sullivan's $N$-bubble conjecture \cite{SullivanMorgan96} has been verified in certain settings for $N\leq 4$ \cite{Morgan, Lawlor, HMRR, Wichiramala, Reichardt08,ReiHeiLaiSpi03}, with the standard quadruple bubble case recently resolved in \cite{PT} in the case of equal area. More recently in Euclidean and spherical settings in $\R^n$, the structure of isoperimetric bubbles is investigated in \cite{MN} where Sullivan's conjecture is solved for $N\le\min{(5,n+1)}$. In comparison, for partitions with multiple unbounded regions $(M\geq 2)$, relatively little was known until recently 
\cite{ABV,BNNS,BroNov,NPT23,NPT25,MX}. 

The isoperimetric partitioning problem also has connections to physical applications, including the geometry of soap bubbles and foams \cite{HMRR, Morgan}. 
The case when there is more than one infinite chamber appears in the modeling of triblock copolymer systems \cite{ABLW24}, where different material phases arrange themselves into patterns that minimize interfacial energy.

Computing local minimizers of this isoperimetric partitioning problem numerically is challenging due to the need to simultaneously enforce multiple competing constraints: regions must maintain prescribed volumes, form a proper partition without overlap, and minimize total perimeter. 
Commonly used methods to this goal are phase field methods \cite{BogBucFra,BogOud,BreDeMaTe,DuFe} and level-set methods \cite{OshSet}.
We base our approach on the sharp interface model based on total variation minimization.
There exist several discretizations of the total variation using finite differences, finite elements, and others, see e.g.\ \cite{Bartels2012,Bartels2015,Bartels2021a,Bartels2021b,BartelsNochettoSalgado2015,CP_learning,Condat,HHSVW,HRH}. 
We also refer to \cite{BartelsMilicevic2016,CP_book} for a discussion of several of the available methods.
The aforementioned references apply their methods predominantly to problems coming from imaging. 
The literature treating partitions is much more limited \cite{BaeYuanTai,CCP,LKYBS,YBTB} and often related to the Potts model or multi-class labeling. 
To the best of our knowledge none of these works include volume constraints.
Given the multiple constraints in our setting, we employ the Alternating Direction Method of Multipliers (ADMM) to accommodate the different conditions.
Let us also point out that closely related primal-dual methods have been successfully applied to convex total variation problems \cite{CP11} and has produced geometrically accurate solutions for problems such as minimal surface computation \cite{WC, Stantejsky}. 
Our discrete formulation introduces a nonconvex constraint to maintain the partition structure, eliminating standard convergence guarantees that hold in the convex setting \cite{Boyd}. 
Despite the lack of general convergence results for ADMM in the nonconvex setting, the method has strong empirical performance across a range of  applications \cite{HLR16, WYZ}. 
This enables us to numerically explore candidate geometries and formulate conjectures for previously uncharacterized partitioning problems. 

The analytical version of the problem that we are interested in can be stated as follows.
Let $N, M\in\mathbb{N}$ and let 
$$V = (V_1,..., V_N)\in\R_{>0}^N\,,$$ 
denote a vector of prescribed volumes for the $N$ proper chambers. 
Let $\Omega_1, ..., \Omega_{N+M}\subset \mathbb{R}^d$ be pairwise disjoint sets of locally finite perimeter that form a partition of $\mathbb{R}^d$, i.e.\ $\mathbb{R}^d = \bigcup_{i=1}^{N+M} \overline{\Omega_i}$ such that 
\[
|\Omega_i| = V_i \quad\text{for } i = 1,\dots,N\,,\]
the remaining $M$ chambers $\Omega_i, i=N+1,...,N+M$ are improper and are having infinite volume.
We seek a collection $\{\Omega_i\}_{i = 1}^{N+M}$ that minimizes locally the total perimeter
\begin{align*}\label{eq:analyt_pb}
E_{N,M}(V)
\ &= \
\inf\; \sum_{i=1}^{N+M} \Per(\Omega_i)
\, ,
\end{align*}
among all partitions with prescribed volume and where $\mathcal{P}(\Omega_i)$ denotes the perimeter of the $i$-th region. 
Here, locally minimizing means that for all $R>0$ and competitors $\widetilde{\Omega_i}$ with $\Omega_i\Delta\widetilde{\Omega_i}\subset B_R(0)$ it holds
\begin{align*}
\sum_{i=1}^{N+M} \Per(\Omega_i\cap B_R(0))
\ \leq \
\sum_{i=1}^{N+M} \Per(\widetilde{\Omega_i}\cap B_R(0))
\, .
\end{align*}

The rest of the article is organized as follows.
In Section~\ref{sec:formulation} we reformulate the above isoperimetric partitioning problem as a problem for functions instead of sets, which relaxes some of the constraints and allows for an easier numerical treatment.
We then describe in Section~\ref{sec:numerical-method} the ADMM optimization procedure, its discretization and numerical implementation, with particular care for the discrete total variation, see Figure~\ref{fig:orientation-plot} and Table~\ref{tab:perimeter}.
Section~\ref{sec:numerical-results} contains a numerical validation of our code for $(1,1)$ and $(1,2)$ clusters, in dimensions 2 and~3. We state our conjectures for the $(3,2),(4,2)$ and $(5,1)$ cluster in Section~\ref{sec:conjectures} and present a rigorous calculation to justify that the ``caterpillar'' configuration has smaller perimeter than the quadruple bubble shape in the $(4,2)$ case.
We finish by presenting extensions of our proposed method to the anisotropic $\ell^1-$perimeter, weighted perimeter and nonlocal interaction terms including an anisotropic nonlocal term as well as the Yukawa potential in Section~\ref{sec:generalizations}.

\section{Reformulation of the minimization problem}
\label{sec:formulation}

In this section, we rephrase the isoperimetric partitioning problem in terms of the characteristic functions $\chi_{\Omega_i}$ of the sets $\Omega_i$, $i=1,...,N+M$. 
We will be working on a periodic domain~$\mathbb{T}^d$, i.e., the cube $[0,L]^d$ with periodic boundary conditions, as our main algorithm to solve the optimality conditions relies on the Fast Fourier Transform and this domain makes it computationally feasible.
Similar periodic formulations have been used to study the Plateau problem for minimal surfaces in \cite{WC} and for triblock-copolymers in \cite{ABLW24}. 

The characteristic functions $\chi_{\Omega_i}$, $i=1,...,N+M$, satisfy the constraints
\begin{equation}\label{eq:partition_constraints}
\begin{aligned}
    &\int_{\mathbb{T}^d} \chi_{\Omega_i} \dx x
\ = \
V_i, \quad\forall i=1,...,N
\, ,\\
&\int_{\mathbb{T}^d} \chi_{\Omega_i}\chi_{\Omega_j} \dx x
\ = \
0, \quad\forall i\neq j
\, ,\\
&\sum_{i=1 }^{N+M} \chi_{\Omega_i} = 1 \quad \text{a.e. in }\mathbb{T}^d\,.
\end{aligned}
\end{equation}

For sets of finite perimeter, $\chi_{\Omega_i}\in BV(\mathbb{T}^d)$ and the perimeter of $\Omega_i$ is the total variation (TV) of $\chi_{\Omega_i}$, 
\begin{align*}
\Per(\Omega_i)
\ &= \
\int_{\mathbb{T}^d} |\nabla\chi_{\Omega_i}| \dx x
\, .
\end{align*}
Our numerical approach relies on finding an energy involving the total variation and the aforementioned constraints that allows us to compute its minimizers, which can be seen to approximate locally minimizing configurations of the underlying partitioning problem. 
To simplify the notation, we write $\chi_i$ instead of $\chi_{\Omega_i}$.

To approximate the total variation term and enforce the constraints numerically, we formulate the problem as an augmented Lagrangian. 
This approach allows the constraints to be imposed progressively and leads to a formulation that can be treated by operator splitting methods. 

To make the minimization problem easier to decompose into simpler subproblems, we follow \cite{WC,Stantejsky} and introduce auxiliary vector fields $p_i$ to represent the distributional gradients $\nabla\chi_i$. 
This allows the total variation of $\chi_i$ to be written as 
\[\Vert p_i\Vert_{L^1} = \int_{\mathbb{T}^d}|p_i(x)|_2 \dx x,\]
where $|\cdot|_2$ denotes the Euclidean norm in $\mathbb{R}^d$. 

We enforce the constraint $p_i = \nabla\chi_i$ using a Lagrange multiplier $\lambda_i$, together with a quadratic penalty with penalty parameter $\tau_\lambda$. 
In the classical formulation, using $L^2-$norms, this forces $\chi_i$ to be in $H^1$ (rather than being a BV function), the contribution of the total variation becomes
\[
\Vert p_i\Vert_{L^1} - \langle\lambda_i, p_i - \nabla\chi_i\rangle_{L^2} + \frac{1}{2\tau_\lambda}\Vert p_i - \nabla\chi_i\Vert_{L^2}^2 
\, .
\]
Here and throughout the article, $\langle\cdot, \cdot\rangle_{L^2}$ and $\Vert\cdot\Vert_{L^2}$ denote the inner product and norm in $L^2(\mathbb{T}^d)$ respectively. 
Note that other norms for the penalization of the difference $p_i-\nabla\chi_i$, such as an $H^{-1}-$norm, are possible and might lead to a reduced smoothing effect for $\chi_i$. 
However, the computational cost of such an alternative would be considerably larger than using the $L^2-$norm.

In addition to the constraint $p_i = \nabla\chi_i$ introduced above, we construct the energy to be minimized by incorporating the constraints \eqref{eq:partition_constraints} for the collection $\{\chi_i\}_{i = 1}^N$. We describe their contributions to the energy below:

\begin{itemize}
 \item \textbf{Volume constraint:} Each region of prescribed volume $\Omega_i$, $i=1,..,N$, must have a volume equal to the chosen value, 
\[
\int_{\mathbb{T}^d}\chi_i\dx x = V_i
\, .
\]
While this constraint could be enforced using a Lagrange multiplier, we instead impose it directly in Fourier space by fixing the zero mode, 
\[\widehat{\chi}_i(0) = V_i.\] 
This is one of the advantages of our approach using the Fourier transform compared to similar methods that use a finite element discretization since it enforces the constraint exactly without introducing additional penalty terms or increasing the complexity of the energy. 
    \item \textbf{Characteristic function constraint:} 
    To enforce that each $\chi_i$ approximates a characteristic function, we impose the condition 
\[\chi_i^2 = \chi_i \qquad \forall i=1,...,N+M\, .\] 
    This constraint is enforced in the augmented Lagrangian by introducing a Lagrange multiplier $\mu_i$, and a quadratic penalty on the deviation $\chi_i^2-\chi_i$ with penalty parameter $\tau_\mu$, resulting in the term:
    \[
    -\big\langle \mu_i, |\chi_i|^2-\chi_i\big\rangle_{L^2} + \frac{1}{2\tau_\mu} \big\Vert |\chi_i|^2 - \chi_i\big\Vert_{L^2}^2
    \, .
    \]
    This relaxation encourages $\chi_i\in \{0,1\}$ while allowing continuous intermediate values during the minimization.
    \item \textbf{Disjointness constraint:} We impose pairwise disjointness between distinct regions through the condition 
\[\langle\chi_i, \chi_j\rangle_{L^2} = 0 \quad\text{for }i\neq j.\]
This constraint is enforced in the augmented Lagrangian using the multiplier $\sigma_{ij}$ and penalty parameter $\tau_\sigma$, giving the term
\[-\sum_{j<i}\sigma_{ij}\langle\chi_i,\chi_j\rangle_{L^2} + \frac{1}{2\tau_\sigma}\sum_{j<i}|\langle\chi_i, \chi_j\rangle_{L^2}|^2.\]
    \item \textbf{Partitioning constraint:} 
    To enforce that the collection $\{\chi_i\}_{i = 1}^{N+M}$ forms a partition of the domain, we impose
    \[
    \sum_{i = 1}^{N+M}\chi_i = 1
    \, .
    \]
    The partitioning constraint is enforced in the augmented Lagrangian using a Lagrange multiplier $\nu$, together with a quadratic penalty with parameter $\tau_\nu$. 
    This results in the following contribution to the energy: 
    \[
    -\Big\langle\nu, \sum_{j= 1}^{N+M}\chi_j - 1\Big\rangle_{L^2} + \frac{1}{2\tau_\nu}\Big\Vert\sum_{j = 1}^{N+M}\chi_j - 1\Big\Vert_{L^2}^2
    \, .
    \]
Together with the characteristic function and disjointness constraints, this helps maintain the partition structure during the minimization and improves numerical stability, especially for larger numbers of regions. 
    \item \textbf{Inpainting term:} 
    In addition to the constraints above, we incorporate a far-field penalization term of the form 
    \[
    \frac{1}{2\tau_g}\Vert \chi_i - g_i\Vert^2_{L^2(\mathbb{T}^d\backslash B_R)}
    \qquad \forall i=1,...,N+M
    \, ,
    \]
    where $\tau_g$ is a penalty parameter, $\mathbb{T}^d$ denotes the periodic computational domain, and $g_i$ is a prescribed function. 
    This term enforces a controlled behavior of the regions outside the disk $B_R$ of radius $R$ centered at the origin, analogous to ``inpainting'' in image processing \cite{CP11,HHSVW}, ensuring stable behavior of the solution outside of $B_R$. 
    The inpainting term prescribes a far field behavior on the periodic domain, replacing the need to specify conditions at infinity. 
    We note that without this term one can in general not hope for uniqueness of a solution as rotations and swapping infinite (or finite) volumes can occur. 
    Our simulations indicate that this behavior does not occur when the inpainting term is included.
    Furthermore, we observed that one does not need to impose the far-field behavior as a constraint and hence we do not need to introduce the associated Lagrange multipliers.
    This reduces considerably the computational cost.
\end{itemize}

\begin{remark}
In early experiments, we observed that explicit pairwise disjointness penalties were unnecessary for problems with a small number of regions $(N\leq 3)$. 
Removing this term reduced computational cost without significantly affecting the degree of overlap as measured by the residual $\sum_{i< j}\langle \chi_i, \chi_j\rangle_{L^2}$. 
For problems involving a larger number of regions $(N\geq 4)$, however, explicit disjointness penalties become necessary to control overlap.
Let us also mention that the conditions enforcing disjoint characteristic functions should not be too strongly penalized, as the discretization of the total variation, introduced in Section~\ref{sec:numerical-method}, only converges for smoothed functions, see \cite{CP11} and references therein.
\end{remark}

Collecting these contributions, we obtain the following energy functional:
\begin{equation}
\begin{aligned}
    E_N(V) &= \sup_{\lambda_i, \mu_i, \sigma_{ij}, \nu} \inf_{\chi_i, p_i} \sum_{i = 1}^{N+M} \Vert p_i\Vert_{L^1} - \langle\lambda_i, p_i -\nabla\chi_i\rangle_{L^2} + \frac{1}{2\tau_\lambda}\Vert p_i -\nabla\chi_i\Vert^2_{L^2}\\
    &\hspace{3.5cm}\qquad - \langle\mu_i, |\chi_i|^2-\chi_i\rangle_{L^2} + \frac{1}{2\tau_\mu}\Vert |\chi_i|^2-\chi_i\Vert^2_{L^2}\\
&\hspace{3.5cm}\qquad -\sum_{j<i}\sigma_{ij}\langle\chi_i, \chi_j\rangle_{L^2} + \frac{1}{2\tau_\sigma}\sum_{j<i}|\langle\chi_i,\chi_j\rangle_{L^2}|^2\\ 
    &\hspace{3.5cm}\qquad -\Big\langle\nu, \sum_{j =1}^{N+M} \chi_j - 1\Big\rangle_{L^2} + \frac{1}{2\tau_\nu}\Big\Vert\sum_{j = 1}^{N+M} \chi_j -1\Big\Vert_{L^2}^2  \\
    &\hspace{3.5cm}\qquad+\frac{1}{2\tau_g}\Vert \chi_i -g\Vert^2_{L^2(\mathbb{T}^d\backslash B_R)}\, .
\end{aligned}
\label{eq:energy}
\end{equation}
 We compute its local minimizers with respect to the primal variables $(\chi_i, p_i)$ by seeking a saddle point in the primal variables and dual variables $(\lambda_i, \mu_i, \sigma_{ij},\nu)$ using the Alternating Direction Method of Multipliers (ADMM). 
In ADMM, the constraints above are enforced through convergence of the primal-dual iteration, in the sense that constraint residuals vanish, and successive updates of the dual variables become negligible, rather than taking the multipliers to infinity \cite{Boyd}. 
The quadratic penalty terms penalize constraint violations and facilitate this enforcement. 

Note that each constraint is paired with its own penalty parameter $(\tau_\lambda, \tau_\mu,\tau_\sigma, \tau_\nu, \tau_g)$, rather than using a single common value. 
This provides separate control over the enforcement strength of the different constraints and improves numerical stability. In particular, we balance the constraints to prevent any single term from dominating the optimization; the selection of these parameters is discussed further in Section~\ref{subsec:parameter-selection}.

\section{Method of numerical minimization}
\label{sec:numerical-method}

In this section we detail the necessary steps to compute the minimizers of \eqref{eq:energy} numerically. 
To this end, we first explain in Section~\ref{subsec:ADMM} the analytical (non-discretized) steps, before introducing the discretization in Section~\ref{subsec:discret_num_impl}.
We discuss the choice of discretization of the total variation in Section~\ref{subsec:discrete_TV} and mention problems related to this choice.
Finally, since the choice of parameters turns out to be crucial for the convergence of our method, we discuss in Section~\ref{subsec:parameter-selection} the choice and possible improvements related to the parameters.

\subsection{Continuous ADMM updates}
\label{subsec:ADMM}

We minimize the augmented Lagrangian \eqref{eq:energy} using ADMM. At each ADMM iteration $k$, the variables $\chi_i$ and $p_i$ are updated sequentially by minimizing the augmented Lagrangian with respect to one variable at a time, while keeping the others fixed, followed by gradient ascent updates of the Lagrange multipliers. We now describe these updates in the continuous setting. 

At iteration $k$, the update for $\chi_i$ is obtained from the optimality condition associated with minimizing the energy \eqref{eq:energy} with respect to $\chi_i$, while holding $p_i$, the multipliers, and the remaining variables $\{\chi_j\}_{j\neq i}$ fixed at their $k$-th iterates. 
This leads to the $\chi$-subproblem
\begin{align*}
    \chi_i^{k+1} &= \arg\min_{\chi_i} - \langle \lambda_i^k, p_i^k-\nabla\chi_i\rangle_{L^2} + \frac{1}{2\tau_\lambda} \Vert p_i^k - \nabla\chi_i\Vert_{L^2}^2\\
    &\hspace{1.2 cm}\qquad-\langle \mu_i^k, |\chi_i|^2 - \chi_i\rangle_{L^2} + \frac{1}{2\tau_\mu}\Vert|\chi_i| - \chi_i\Vert_{L^2}^2\\
    &\hspace{1.2 cm}\qquad-\sum_{j<i}\sigma_{ij}\langle\chi_i, \chi_j\rangle_{L^2} + \frac{1}{2\tau_\sigma}\sum_{j<i}|\langle\chi_i,\chi_j\rangle_{L^2}|^2\\
    &\hspace{1.2 cm}\qquad-\Big\langle\nu^k, \sum_{j =1}^{N+M}\chi_j - 1\Big\rangle_{L^2} + \frac{1}{2\tau_\nu}\Big\Vert\sum_{j =1}^{N+M}\chi_j -1\Big\Vert^2_{L^2}\\
    &\hspace{1.2 cm}\qquad+\frac{1}{2\tau_g}\Vert \chi_i -g\Vert^2_{L^2(\mathbb{T}^d\backslash B_R)}
    \, .
\end{align*}
The associated Euler-Lagrange equation is a Poisson-type equation given by 
\begin{equation}\label{eq:chi-continuous}
\begin{aligned}
    - \Delta\chi_i &= -\nabla\cdot p_i + \tau_\lambda(\nabla\cdot\lambda_i) + (2\chi_i - 1)\left(-\tau_\lambda\mu_i + \frac{\tau_\lambda}{\tau_\mu}(\chi_i^2-\chi_i)\right)\\
    &\hspace{0.5cm}\qquad-\sum_{j<i} \chi_j\left(\tau_\lambda\sigma_{ij} - \frac{\tau_\lambda}{\tau_\sigma}\langle\chi_i, \chi_j\rangle_{L^2}\right)-\tau_\lambda\nu + \frac{\tau_\lambda}{\tau_\nu}\left(\sum_{j=1}^{N+M}\chi_j -1\right)\\
    &\hspace{0.5cm}\qquad\qquad+\frac{\tau_\lambda}{\tau_g}(\chi_i-g_i)\big|_{\mathbb{T}^d\backslash B_R}
    \, ,
\end{aligned}
\end{equation}
where the iteration indices are omitted for clarity. 

Similarly, the variable $p_i$ is updated by minimizing the energy \eqref{eq:energy} with respect to $p_i$, while holding $\chi_i^{k+1}$ and the remaining variables fixed at their current iterates. This gives the $p$-subproblem
\[
p_i^{k+1} = \arg\min_{p_i}\left(\Vert p_i\Vert_{L^1} - \langle \lambda_i^k, p_i\rangle + \frac{1}{2\tau_\lambda}\Vert p_i - \nabla\chi_i^{k+1}\Vert^2_{L^2}\right)
\, . 
\]
Since the above minimization problem is nonsmooth due to $\Vert p_i\Vert_{L^1}$, we derive the optimality condition in terms of the subdifferential, yielding
\[0\in \partial\Vert p_i\Vert_{L^1} - \lambda_i^k + \frac{1}{\tau_\lambda}(p_i - \nabla\chi_i^{k+1})\,.\]
For notational convenience, we define $z = \nabla\chi_i^{k+1} + \tau_\lambda\lambda_i^k$ and so we obtain the pointwise inclusion 
\[\frac{z-p_i}{\tau_\lambda}\in\partial|p_i|_2.\]
The subdifferential is given by 
\[\partial|p_i|_2 = \begin{cases}
    \left\{\frac{p_i}{|p_i|_2}\right\},& p_i \neq 0\,,\\
    \{q\in\mathbb{R}^d:|q|_2\leq 1\},&p_i = 0\,.
    \end{cases}
\]
We consider the cases $p_i\neq 0$ and $p_i = 0$ separately. If $p_i = 0$, then the above inclusion reduces to  
\[\frac{z}{\tau_\lambda}\in \{q\in\mathbb{R}^d:|q|_2\leq 1\}\,,\]
which is equivalent to $|z|_2 \leq \tau_\lambda$. If $p_i\neq 0$, then 
\[\frac{z-p_i}{\tau_\lambda} = \frac{p_i}{|p_i|_2} \implies z = \left(1+\frac{\tau_\lambda}{|p_i|_2}\right)p_i\,.\]
Taking norms gives $|z|_2 = |p_i|_2 + \tau_\lambda$. Hence $|p_i|_2 = |z|_2-\tau_\lambda$. Since $p_i\neq 0$, this requires $|z|_2>\tau_\lambda$. Substituting this into the equation above gives
\[p_i = \left(1-\frac{\tau_\lambda}{|z|_2}\right)z\,.\]
Combining both cases, we obtain 
\[p_i = \begin{cases}
    0, & |z|_2 \leq \tau_\lambda\,,\\
    \left(1-\frac{\tau_\lambda}{|z|_2}\right)z, &|z|_2 >\tau_\lambda\,.
\end{cases}\]
Equivalently,
\[p_i = \max\left(1-\frac{\tau_\lambda}{|z|_2},0\right)z\,.\]
Thus, the solution of the subproblem is given by  
\[
p_i^{k+1} = \text{Shrink}_{\tau_\lambda}(\nabla\chi_i^{k+1} + \tau_\lambda\lambda_i^k) 
\, ,
\]
where $\text{Shrink}_{\tau_\lambda}(\cdot)$ denotes the pointwise vector shrinkage operator \cite{Boyd}, defined by 
\begin{equation}\label{eq:shrinkage}
   \text{Shrink}_{\tau_\lambda}(z) = \max\left(1 - \frac{\tau_\lambda}{|z|_2}, 0\right)z
\,. 
\end{equation}
Finally, the Lagrange multipliers are updated by gradient ascent steps associated with the corresponding constraints. 
\begin{equation}
\begin{cases}
    \lambda_{i}^{k+1} &= \lambda_i^k - \eta(p_i^{k+1} -\nabla\chi_i^{k+1})\\
    \mu_{i}^{k+1} &= \mu_i^k - \eta (|\chi_{i}^{k+1}|_2^2 - \chi_i^{k+1})\\
    \sigma_{ij}^{k+1} &= \sigma_{ij}^k - \eta\langle\chi_i^{k+1}, \chi_j^{k+1}\rangle_{L^2}\\
    \nu^{k+1} &= \nu^k - \eta\left(\displaystyle\sum_{j =1}^{N+M}\chi_j^{k+1} -1\right)
\end{cases}.
\label{eq:multiplier-updates}
\end{equation}

Together, these updates define one iteration of an ADMM primal-dual scheme. 
To implement this ADMM scheme numerically, we now specify a spatial discretization and derive explicit update rules for each subproblem. These details are presented in Section~\ref{subsec:discret_num_impl}.

\subsection{Discretization and numerical implementation}
\label{subsec:discret_num_impl}

We present the details of the implementation in a two dimensional setting to keep formulas simple and readable, although they easily generalize to the $d-$dimensional setting.

\subsubsection{Discretization choices}
We discretize the periodic computational domain $\mathbb{T}^{2} = [0,L_x]\times [0,L_y]$ using a uniform grid with spacing $h_x = L_x/N_x$ and $h_y = L_y/N_y$, where $N_x$ and $N_y$ are the number of grid points in each direction. 
As we will see later, we choose to solve the PDE \eqref{eq:chi-continuous} numerically using the Fast Fourier Transform (FFT).
To achieve optimal efficiency of the FFT, $N_x$ and $N_y$ are chosen to be powers of two. 
All functions are represented at grid nodes, and periodic boundary conditions are imposed in both directions. 

The derivatives are approximated using second-order central finite differences to obtain symmetric discrete operators and avoid introducing additional directional bias at the grid scale. 

For a grid function $u = \{u_{m,n}\}$, the discrete gradient and Laplacian are defined by 
\begin{align*}
    (\nabla_h u)_{m,n} = \left(\frac{u_{m+1,n} - u_{m-1,n}}{2h_x}, \frac{u_{m, n+1} - u_{m,n-1}}{2h_y}\right)
    \, ,
\end{align*}
and 
\begin{align*}
    (\Delta_h u)_{m,n} = \frac{u_{m+1,n}+u_{m-1,n}-2u_{m,n}}{h_x^2} + \frac{u_{m, n+1}+u_{m, n+1} -2u_{m,n}}{h_y^2}
    \, .
\end{align*}
The discrete $L^2$ inner product is given by 
\[
\langle a,b\rangle := h_xh_y \sum_{m,n} a_{m,n}b_{m,n}
\, .
\]
The discrete TV of a grid function $u$ is defined as 
\[
TV(u) := h_xh_y \sum_{m,n} |(\nabla_h u)_{m,n}|_2
\, .
\]
This is the standard ``isotropic'' discrete TV \cite{Condat}, we further discuss this choice in Section~\ref{subsec:discrete_TV}.

\subsubsection{Implementation of the ADMM updates}
With this discretization in place, the ADMM iteration described in Section~\ref{subsec:ADMM} can be written fully in discrete form. 
We first describe the update for $\chi_i$, followed by the update for $p_i$, and finally the multiplier update. 

The update for $\chi_i$ follows from the optimality condition \eqref{eq:chi-continuous}. Discretizing this equation yields the update $\chi_i^{k+1}$ as the solution of the discrete Poisson equation 

\begin{equation}\label{eq:discrete-poisson}
\begin{aligned}
    -\Delta_h \chi_i^{k+1}  &= -\nabla_h\cdot p_i^{k+1} + \tau_\lambda\nabla_h\cdot\lambda_i^k \\
     &\qquad  +(2\chi_i^k - 1)\left(-\tau_\lambda\mu_i^k - \frac{\tau_\lambda}{\tau_\mu}\big((\chi_i^k)^2 - \chi_i^k\big)\right)\\
     &\qquad -\sum_{j<i}\chi_j^k\left(\tau_\lambda\sigma_{ij} - \frac{\tau_\lambda}{\tau_\sigma}\langle\chi_i, \chi_j\rangle_{L^2}\right)\\
     &\qquad -\tau_\lambda\nu^k +\frac{\tau_\lambda}{\tau_\nu} \left(\sum_{j = 1}^{N+M}\chi_j^k -1\right) + \frac{\tau_\lambda}{\tau_g}(\chi_i^k-g_i)\big|_{\mathbb{T}^2\backslash B_R}
     \, .
\end{aligned}
\end{equation}
As in \cite{WC} and since the computational grid is periodic, we work in Fourier space, where the discrete Laplacian $\Delta_h$ is diagonalized by the discrete Fourier transform (DFT).

To solve the Poisson equation \eqref{eq:discrete-poisson}, the right-hand side, which we will denote as $f_i$, is assembled on the discrete grid and then transformed via the DFT. Thus, the solution in Fourier space is 
\begin{equation}
\widehat{\chi}_i^{k+1}(q) = \frac{\widehat{f}_i^{k}(q)}{\lambda(q)}\,, \quad \lambda(q) = -4\left(\frac{\sin^2(\pi q_x)}{h_x^2}+\frac{\sin^2(\pi q_y)}{h_y^2}\right)\,.
\label{eq:chi-fft}
\end{equation}
We refer to Appendix~\ref{sec-appendixA} for a detailed derivation.
The diagonalization in Fourier space simplifies the Poisson equation \eqref{eq:discrete-poisson}, since the discrete Laplacian acts by multiplication with $\lambda(q)$, so that the equation is solved by pointwise division for each mode $q\in \{0,\frac 1N,\dots,\frac{N-1}N\}$. The zero frequency mode requires special treatment since $\lambda(\mathbf{0}) = 0$.  We fix
\begin{align*}
   \widehat{\chi}_i^{k+1}(0,0)  = V_i
   \, ,
\end{align*}
which enforces the discrete volume constraint exactly without introducing additional penalty terms. Note that the value of the zero-frequency mode depends on the normalization of the DFT and must be set accordingly to enforce the volume constraint. 
The inverse FFT is then applied to recover $\chi_i^{k+1}$ in physical space. 
This yields an $\mathcal{O}(N_xN_y\log N_xN_y)$ update for each~$\chi_i$.

Other choices to solve the PDE \eqref{eq:chi-continuous} such as via finite elements or finite differences are possible, and have been employed for a similar problem in \cite{Stantejsky}.
The main reason to choose FFT over other methods is the computational efficiency and convenient treatment of the volume constraint, which would otherwise need to be enforced using $N+M$ additional Lagrange multipliers.
We also point out that the use of FFT allows us to generalize our method to include nonlocal terms with a convolution kernel that turn into a simple product in Fourier space, see Section~\ref{subsec:nonlocal}.

\bigskip

\begin{algorithm}[h!]
\caption{ADMM iteration scheme}
\label{alg:admm}
\SetAlgoLined
\KwIn{Initial characteristic functions $\chi_i^{(0)}$, multipliers $\lambda_i^{(0)}, \mu_i^{(0)}, \sigma_{ij}^{(0)}, \nu^{(0)}$, penalty parameters $\tau_\lambda, \tau_\mu, \tau_\sigma, \tau_\nu, \tau_g >0$ and step size $\eta>0$.}
\KwOut{Minimizers $\chi_i$.}
\For{$k = 0,1,2,\dots$ \textnormal{until the stopping criterion is satisfied}}{
\If{$k = 0$}{
Update only $p_i$ and the multipliers using $\chi_i^{(0)}$. 
}
\Else{ For each region $i = 1,\dots,N+M:$

\vspace{0.4 em}
\textbf{1. Update $\chi_i$:} Solve the discrete Poisson equation for $\chi_i^{(k+1)}$ in Fourier space using FFT as described above.\\
\vspace{0.4 em}
\textbf{2. Update $p_i$:} Apply the shrinkage operation
\[
p_i^{(k+1)} = \text{Shrink}_{\tau_\lambda}(\nabla_h\chi_i^{k+1} + \tau_\lambda\lambda_i^k)
\]\\
\vspace{0.4 em}
\textbf{3. Update multipliers:}
\begin{align*}
\lambda_i^{(k+1)} &= \lambda_i^{(k)} - \eta(p_i^{(k+1)} - \nabla_h \chi_i^{(k+1)},\\
\mu_i^{(k+1)} &= \mu_i^{(k)} - \eta((\chi_i^{(k+1)})^2 - \chi_i^{(k+1)}),\\
\sigma_{ij}^{(k+1)} &= \sigma_{ij}^{(k)} - \eta\langle\chi_i^{(k+1)},\chi_j^{(k+1)}\rangle_{L^2},\\
\nu^{(k+1)} &= \nu^{(k)} - \eta\left(\sum_{j=1}^{N+M}\chi_j^{(k+1) } -1\right). 
\end{align*}
\vspace{0.4 em}
\textbf{4. Periodic projection (optional):} Every $K$ iterations (with $K$ fixed), project $\chi_i^{k}$ pointwise onto $\{0,1\}$ by 
\begin{align*}
    \chi_i^{k} \leftarrow \begin{cases}
        1, \quad \text{ if }\chi_i^{k} \geq 0.5\,,\\
        0, \quad \text{ if }\chi_i^{k} < 0.5\,.
    \end{cases}
\end{align*}
}}
\end{algorithm}

\bigskip

The update for $p_i$ follows from the optimality condition \eqref{eq:shrinkage} and is given by a pointwise shrinkage operator. On the discrete grid, this yields 
\begin{align*}
    p_i^{k+1} = \text{Shrink}_{\tau_\lambda}(\nabla_h\chi_i^{k+1} + \tau_\lambda\lambda_i^k)
    \, .
\end{align*}
This computation depends only on local values of $\chi_i^{k+1}$ and $\lambda_i^k$ and is therefore performed independently at each grid node. 
As a result, the $p_i$ update has linear complexity in the number of grid points and is easily parallelizable. 

Finally, the multipliers $\lambda_i, \mu_i, \nu$ are updated by performing gradient ascent steps on the dual variables associated with the constraints, as given in \eqref{eq:multiplier-updates}.
The complete iterative procedure is summarized in  Algorithm~\ref{alg:admm}.

The periodic projection step enforces the characteristic function constraint $\chi_i\in \{0,1\}$ while allowing the ADMM iterates to evolve in a relaxed continuous space between projections. The projection frequency $K$ is fixed and chosen empirically. Applying the projection at every iteration was found to cause numerical instability, whereas periodic projection strikes a better balance between enforcing the constraint and maintaining convergence. We use the projection step in the multi-region setting, where, without it, certain phases were observed to collapse, spreading their volume throughout the domain rather than forming a distinct partition. 

\subsubsection{Stopping criterion}
\label{subsec:stopping-criteria}

In this section, we describe the stopping criteria used for the ADMM iterations, which are based on primal feasibility and a perimeter condition. A standard way to assess convergence of ADMM is to monitor the primal and dual residuals, which measure how well the constraints are satisfied and how close the iterates are to satisfying the optimality conditions. In practice, iterations are terminated when these residuals fall below a tolerance that is typically chosen empirically and depends on the problem. In nonconvex settings, residual-based stopping criteria are widely used \cite{Liu,Xu}. In our approach, they form the primary stopping criterion. We additionally include a perimeter criterion, since primal feasibility alone does not necessarily ensure good objective values. 

Since multiple constraints are enforced in our energy \eqref{eq:energy}, we define a separate primal residual for each constraint. Following the ADMM stopping criteria suggested in \cite{Boyd}, we compare each primal residual against a tolerance with absolute and relative components. In each case, the relative tolerance is scaled by a quantity reflecting the magnitude of the corresponding constraint. This ensures that each residual is measured relative to its natural scale, so that the notion of ``small'' is meaningful across all constraints. The stopping criteria are given by 
\begin{equation}
\begin{aligned}
    &\Vert p^k - \nabla\chi^k\Vert_{L^2} \leq \varepsilon_1^{\mathrm{abs}} + \varepsilon_1^{\mathrm{rel}}\max(\Vert p^k\Vert_{L^2}, \Vert\nabla\chi^k\Vert_{L^2})\,,\\[.4em]
    &\Vert (\chi^k)^2 - \chi^k\Vert_{L^2} \leq \varepsilon_2^{\mathrm{abs}} + \varepsilon_2^{\mathrm{rel}}\max(\Vert(\chi^k)^2\Vert_{L^2}, \Vert \chi^k\Vert_{L^2})\,,\\[.4em]
    &|(\langle\chi_i, \chi_j\rangle)_{i<j}|_2 \leq \varepsilon_3^{\mathrm{abs}} + \varepsilon_3^{\mathrm{rel}}\Vert(\langle\chi_i, \chi_j\rangle)_{i,j}\Vert_F\,,\\[.3em]
    &\bigg\Vert\sum_{j = 1}^{N+M}\chi_j^k -1\bigg\Vert_{L^2} \leq \varepsilon_4^{\mathrm{abs}} + \varepsilon_4^{\mathrm{rel}}\max\bigg(\bigg\Vert\sum_{j=1}^{N+M}\chi_j^k\bigg\Vert_{L^2}, \sqrt{|\Omega|}\bigg)\,,
\end{aligned}
\label{eq:stopping-residuals}
\end{equation}
where $\Omega$ denotes the computational domain and $|\Omega|$ its area. Note that for the third condition, we measure the constraint violation using the Euclidean norm of the vector of pairwise inner products $(\langle\chi_i, \chi_j\rangle)_{i<j}$. The relative tolerance is scaled by the Frobenius norm of the full inner-product matrix $(\langle\chi_i,\chi_j\rangle)_{i,j}$. We select $\varepsilon_\alpha^{\mathrm{rel}} \in [10^{-4},10^{-3}]$ following standard practices \cite{Boyd}, and choose $\varepsilon_\alpha^{\mathrm{abs}}$ small enough to ensure approximate feasibility, without requiring unattainably strict tolerances.

The dual residuals also provide information about the optimality of the iterates. In the nonconvex setting, convergence to a point satisfying first-order optimality conditions is equivalent to convergence to a stationary point, but such points are not necessarily globally optimal \cite{HLR16}. In this case, further reduction of the dual residuals through continued iterations may not lead to meaningful improvement in the objective value, as the iterates may converge to a stationary point that is not globally optimal. For this reason, we monitor the dual residuals to ensure they remain bounded (suggesting that the algorithm is not diverging), but we do not use them as a stopping criterion. Instead, we prioritize achieving approximate primal feasibility as defined in \eqref{eq:stopping-residuals}, together with low objective values (total perimeter). 

We include an additional heuristic condition based on the behaviour of the perimeter in addition to the primal feasibility criterion. Once primal feasibility is approximately satisfied, we monitor changes in the perimeter between successive checks. We terminate the ADMM iterations when the perimeter fails to decrease over a fixed number (e.g., five) of consecutive monitoring intervals, and return the iterate with the lowest perimeter up to that point. This serves as a practical indicator that further iterations are unlikely to significantly improve the objective, while directly tracking the geometric quantity of interest. Using this stopping criterion, the perimeter error with respect to the analytic minimizer decays as $h\rightarrow 0$ in our numerical experiments (see Section~\ref{subsec:validation}). 

\medskip

This stopping criterion is motivated by the following empirical observation. In our numerical experiments, we observe that continuing the ADMM iterations beyond this point often leads to iterates with higher perimeter, despite improved constraint satisfaction. Moreover, these later configurations tend to result in geometries that do not match the expected continuous minimizers.
In particular, once the perimeter begins to increase, the iterations have typically entered a regime where further reductions in constraint violations are achieved at the expense of the objective. This behaviour may be influenced by grid anisotropy, which can bias the discrete perimeter toward grid-aligned configurations. This motivates the use of the perimeter-based monitoring as a stopping criterion. 

Building on the observation that perimeter increases coincide with diminishing returns in constraint reduction, we also explore an alternative heuristic based on the relative changes in the different components of the energy \eqref{eq:energy}. Once the total perimeter begins to increase, we monitor the ratio between the increase in perimeter and the decrease in the constraint-related terms in the energy. In our experiments, stopping the iterations when this ratio falls below a fixed fraction of its initial value (e.g., one half) yields results that are comparable to the perimeter-based criterion described above.

\subsection{Discrete total variation}
\label{subsec:discrete_TV}
In the continuous setting, the TV is rotationally invariant, however, this invariance is not preserved exactly under standard discretizations. 
Indeed, commonly used discrete formulations exhibit orientation-dependent behavior associated with underlying grid geometry, as can be seen for example in the comparison done in \cite{CP_book,Condat}. 

Despite the availability of alternative discretizations designed to improve rotational invariance \cite{AM,Bartels2021a,Bartels2021b,CP_learning,Condat,HHSVW,HRH}, we use the standard discrete TV in this work for its simplicity and computational efficiency. 
In particular, this formulation is well-suited for ADMM and the solving using FFT as it leads to simple, closed-form proximal updates \cite{CP11}, whereas alternative discretizations often introduce additional constraints \cite{CP_book,Condat}. 
  
\begin{figure}[ht]
    \centering
    \includegraphics[width=0.8\linewidth]{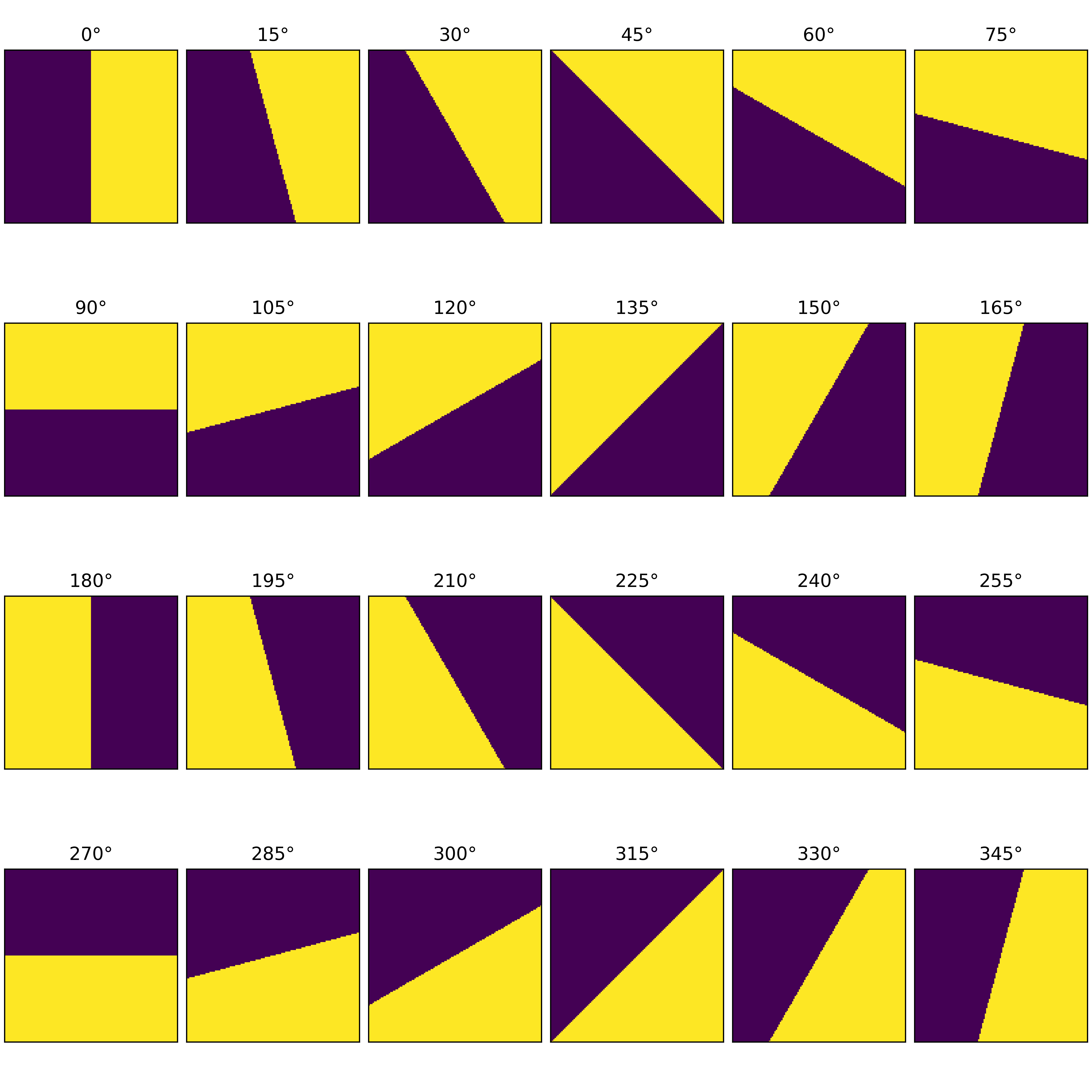}
    \caption{Each panel represents a characteristic function of a two-region partition, with a straight separating interface aligned at the indicated angle. This setup is used as a simple test case for the discrete total variation at finite resolution (see Table~\ref{tab:perimeter}).}
    \label{fig:orientation-plot}
\end{figure}

To provide numerical context for the finite resolution behavior of the discrete total variation, we perform a simple experiment in which a straight interface is rotated through different angles (Figure~\ref{fig:orientation-plot}). 
We compute the perimeter using the discrete TV and compare it to the true Euclidean perimeter. By examining how the resulting TV scales with grid resolution, we assess the discretization's convergence behavior and dependence on orientation. 
\begin{table}[ht]
\centering
\caption{For each orientation shown in Figure~\ref{fig:orientation-plot}, the discrete $TV$ is evaluated on grids of size $N = 64,128,...,4096$ and fitted to $\log(TV) = \alpha\log N + \log C$. 
The number $C$ represents the extrapolated discrete perimeter and $\alpha$ gives the observed order of convergence. 
The relative error (with respect to $L_{\mathrm{true}}$) is reported before and after applying a $10^{-12}$ shift to remove subpixel alignment effects.}
\vspace{1.5 em}
\label{tab:perimeter}
\begin{tabular}{cccccc}
\hline 
Angle ($^\circ$) & $C$& $\alpha$ &$L_{\text{true}}$ & \makecell{Relative Error (\%) \\ (original)} & \makecell{Relative Error (\%) \\ (shifted)} \\
\hline 
0  &  1.00000   & 1.000   &1.00000    &0.000&    0.000\\
15 &  1.10149   &1.001    &1.03528    &6.396&    6.396\\ 
30 &  1.23298   &1.001    &1.15470    &6.779&    6.779\\
45 &  1.41397   &1.002    &1.41421    &\textbf{-0.017}&   \textbf{-1.966}\\
60 &  1.23298   &1.001    &1.15470    &6.779&    6.779\\
75 &  1.10149   &1.001    &1.03528    &6.396&    6.396\\ 
90 &  1.00000   &1.000    &1.00000    &0.000&    0.000\\
105 & 1.10149   &1.001    &1.03528    &6.396&    6.396\\
120 & 1.23298   &1.001    &1.15470    &6.779&    6.779\\
135 & 1.41397   &1.002    &1.41421    &\textbf{-0.017}&   \textbf{-1.966}\\
150 & 1.23298   &1.001    &1.15470    &6.779&    6.779\\
165 & 1.10149   &1.001    &1.03528    &6.396&    6.396\\ 
180 & 1.00000   &1.000    &1.00000    &0.000&    0.000\\
195 & 1.10149   &1.001    &1.03528    &6.396&    6.396\\ 
210 & 1.23298   &1.001    &1.15470    &6.779&    6.779\\
225 & 1.39365   &1.002    &1.41421    &\textbf{-1.454}&   \textbf{-1.966}\\ 
240 & 1.23298   &1.001    &1.15470    &6.779&    6.779\\
255 & 1.10149   &1.001    &1.03528    &6.396&    6.396\\
270 & 1.00000   &1.000    &1.00000    &0.000&    0.000\\
285 & 1.10149   &1.001    &1.03528    &6.396&    6.396\\ 
300 & 1.23298   &1.001    &1.15470    &6.779&    6.779\\
315 & 1.39365   &1.002    &1.41421    &\textbf{-1.454}&   \textbf{-1.966}\\
330 & 1.23298   &1.001    &1.15470    &6.779&    6.779\\
345 & 1.10149   &1.001    &1.03528    &6.396&    6.396\\ 
\end{tabular}
\end{table}
Table~\ref{tab:perimeter} reveals an orientation dependence in the discrete TV-based perimeter measurement. 
While the fitted convergence rate satisfies $\alpha \approx 1$ for all tested orientations, indicating linear scaling with grid resolution, the relative error depends strongly on the interface orientation. 
In particular, the discrete TV is exact for interfaces aligned with the grid axes $(0^\circ, 90^\circ, 180^\circ, 270^\circ)$, while intermediate angles introduce a systematic bias. 

\begin{remark} On a square grid, one would expect by symmetry that interfaces oriented at angles differing by $90^\circ$ (in particular $45^\circ, 135^\circ, 225^\circ, 315^\circ)$ to yield identical discrete perimeter measurements. 
The small discrepancies observed in Table~\ref{tab:perimeter} arise from subpixel alignment when the interface passes exactly through grid points. 
To eliminate this, we shifted the interface by a distance of $10^{-12}$. 
\end{remark}
At finite resolution, this orientation dependence can affect the relative cost assigned to interfaces with different alignments. 
In particular, interfaces aligned with the computational grid incur a lower discrete cost per unit length, whereas curved interfaces must be approximated by segments with locally varying orientations, which can introduce additional discretization error. 
This behavior is a standard feature of discrete total variation formulations and is most pronounced on coarse grids.

Within the ADMM framework, the influence of grid-dependent effects at finite resolution can be moderated through appropriate parameter choices that avoid overly rigid enforcement of the characteristic function constraint. 
While the discrete total variation exhibits orientation dependence at finite resolution, this effect does not prevent convergence of the computed minimizers under grid refinement. 
In Section~\ref{sec:numerical-results}, we provide numerical evidence that both geometric and energetic quantities converge as $h\rightarrow 0$.

\subsection{Parameter selection}  
\label{subsec:parameter-selection}
In this section, we discuss the role of parameter selection in our numerical approach and its impact on the resulting solutions.
The nonconvexity introduced by the characteristic function constraint leads to an augmented Lagrangian with multiple stationary points, making the minimization sensitive to these choices. As a result, ADMM may converge to different minimizers depending on the penalty parameters and the initialization \cite{Boyd}. In this setting, the parameters influence not only the convergence speed but also the selection of stationary points, thereby affecting the geometric structure of the resulting configurations. This calls for careful tuning of the parameters to achieve the desired balance. 

While taking $\tau_\mu$ sufficiently small, as is common in nonconvex formulations, can stabilize ADMM iterations in our numerical approach by dominating the nonconvex term \cite{HLR16}, it also suppresses interaction between the remaining constraints and can hinder the formation of the expected interface geometry. 
This motivates examining how the balance between the characteristic function constraint and the remaining terms in the formulation affects their interaction. 

\begin{figure}[ht]
    \centering
    \begin{subfigure}{0.3\linewidth}
        \centering
        \includegraphics[width=\linewidth]{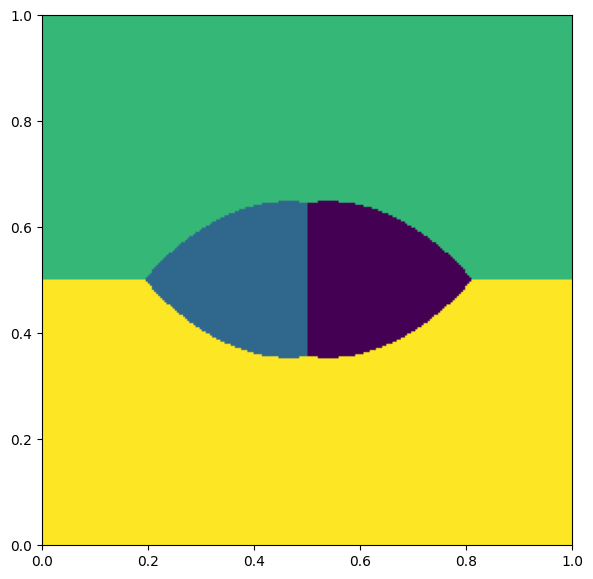}
        \caption{}
    \end{subfigure}
    \begin{subfigure}{0.3\linewidth}
        \centering
        \includegraphics[width=\linewidth]{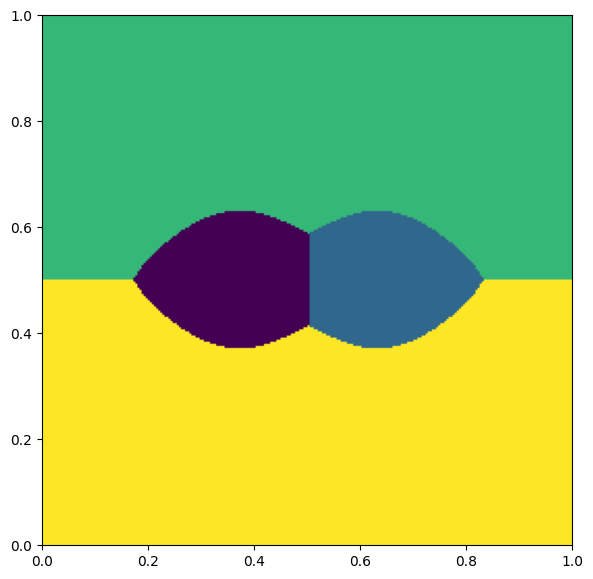}
        \caption{}
    \end{subfigure}
    \caption[Sensitivity of ADMM solutions to penalty parameter choices]{(a) Configuration obtained using a uniform $\tau_{\mu}$ chosen to match the relative scaling used for the $(1,2)$-cluster, approximately two orders of magnitude smaller than $\tau_\lambda$.\\
    (b) Configuration obtained with the same value of $\tau_\lambda$ and a smaller value of $\tau_\mu$, corresponding to stronger enforcement of the characteristic function constraint.}
    \label{fig:weak tau_mu}
\end{figure}

In numerical experiments, we observe that strong uniform enforcement of the constraint $\chi^2=\chi$, which enforces $\chi\in \{0,1\}$, tends to promote grid-aligned configurations and suppress curved interfaces by dominating the other constraints. 
Conversely, weakening this constraint improves interface curvature, but leads to poorly resolved triple junctions. 
The classical $120^\circ$ triple junction geometry, consistent with regularity theory for locally minimizing partitions, is observed when the constraint is appropriately balanced: weak enough to allow interface adjustment, yet strong enough to prevent phase overlap. 
An example of this sensitivity is shown in Figure~\ref{fig:weak tau_mu} for a $(2,2)$-cluster. 

\subsubsection{Location-dependent constraint enforcement}
Suitable uniform choices of $\tau_\mu$ can be effective for certain partition problems. 
However, this sensitivity is particularly pronounced in problems involving one infinite phase and two or more finite phases, such as the double bubble. 
In such cases, these competing effects demonstrate that, under uniform enforcement of the characteristic function constraint, neither strong nor weak enforcement alone consistently produce solutions aligned with the underlying partition problem. 

To balance these effects, we relax the constraint away from junction regions, allowing interfaces to adjust their curvature, while enforcing it strongly near junctions. 
The penalty parameter $\tau_\mu(x)$ is updated during the ADMM iteration at selected steps based on a local measure of phase overlap. 
At selected ADMM iterations, we construct an overlap indicator based on the current characteristic functions $\{\chi_i\}_{i = 1}^{N+M}$ to identify regions where multiple phases are simultaneously present, corresponding to potential junction regions. 
Specifically, we define 
\[
D(x) = \sum_{i<j}\chi_i(x)\chi_j(x)
\, ,
\]
which is nonzero where phases are not well separated. 
To reduce grid-scale oscillations and avoid sharp transitions, $D(x)$ is smoothed via a soft thresholding operation. This replaces a hard cutoff for detecting junction regions with a smooth transition based on the value of $D(x)$. The resulting field is then used to adjust the penalty strength, increasing it in regions of higher overlap (i.e., where $D(x)$ is large). The penalty is introduced gradually over iterations for stability. Note that this construction is empirically motivated and designed to balance competing geometric effects, rather than to enforce a specific convergence guarantee. 
Among the examples considered in this article, only the double bubble requires this modification, for all other configurations, uniform parameter choices are sufficient.

\begin{figure}[ht]
    \centering
    \begin{subfigure}{0.3\linewidth}
        \centering
        \includegraphics[width=\linewidth]{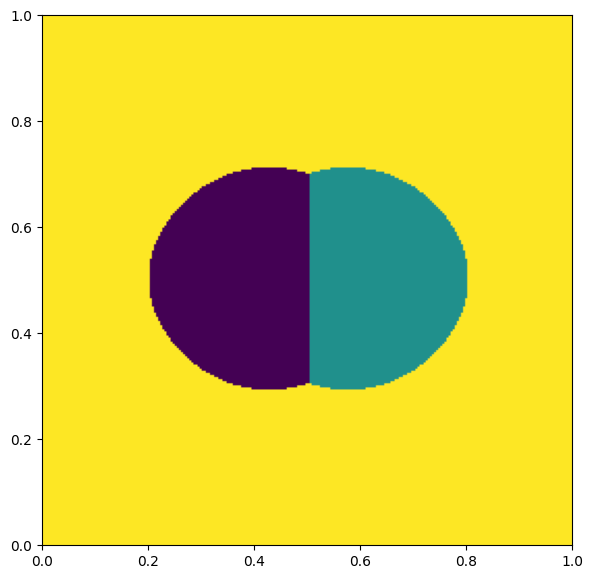}
        \caption{Uniform enforcement}
    \end{subfigure}
    \begin{subfigure}{0.3\linewidth}
        \centering
        \includegraphics[width=\linewidth]{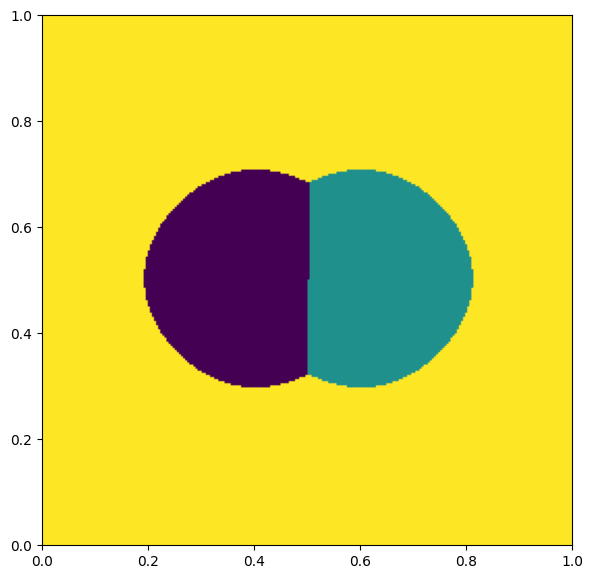}
        \caption{Adaptive enforcement}
    \end{subfigure}
    \caption[Double bubble illustrating the effect of constraint enforcement]{Double bubble illustrating the effect of constraint enforcement. Adaptive enforcement qualitatively improves triple junction definition.}
    \label{fig:double-bubble}
\end{figure}

We consider the double bubble, where uniform enforcement of the characteristic constraint leads to a trade-off between junction formation and interface curvature. Figure~\ref{fig:double-bubble} compares the results obtained with uniform and location-dependent enforcement. 

For the $(2,2)$-cluster, uniform enforcement of the characteristic constraint already yields well-resolved junctions and curved interfaces. 
We therefore use this case to assess whether the adaptive strategy introduces geometric bias. 
To this end, we apply the adaptive enforcement strategy to the $(2,2)$-cluster using the same initialization and parameters $(\tau_\lambda, \tau_g,  \tau_\sigma, \tau_\nu, \eta)$ as in Figure~\ref{fig:weak tau_mu}, with the starting $\tau_\mu$ chosen from the weakly enforced case. 
\begin{figure}[ht]
    \centering
    \begin{subfigure}[t]{0.3\linewidth}
        \centering
        \includegraphics[width=\linewidth]{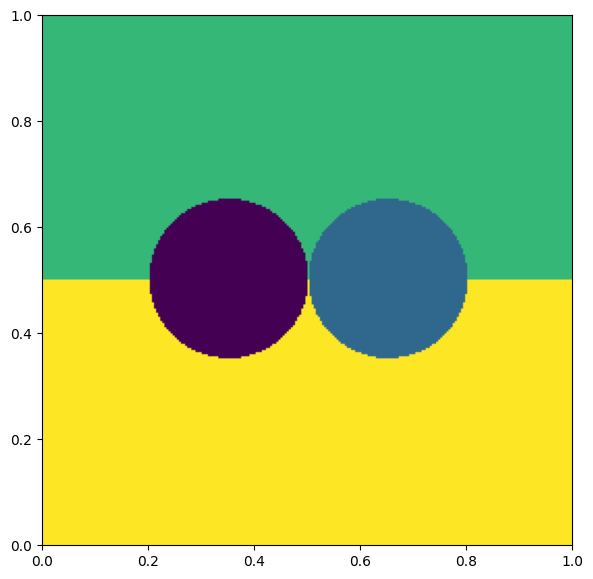}
        \caption{Initial configuration}
    \end{subfigure}
    \begin{subfigure}[t]{0.3\linewidth}
        \centering
        \includegraphics[width=\linewidth]{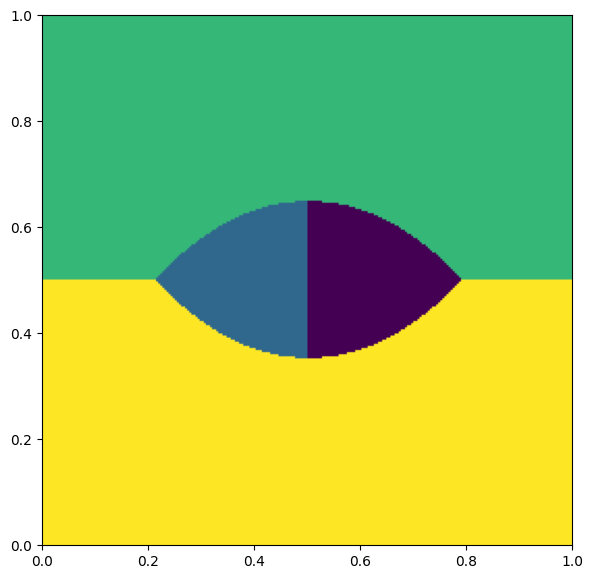}
        \caption{\centering Intermediate configuration \\ (5,000 iterations)}
    \end{subfigure}
    \begin{subfigure}[t]{0.3\linewidth}
        \centering
        \includegraphics[width=\linewidth]{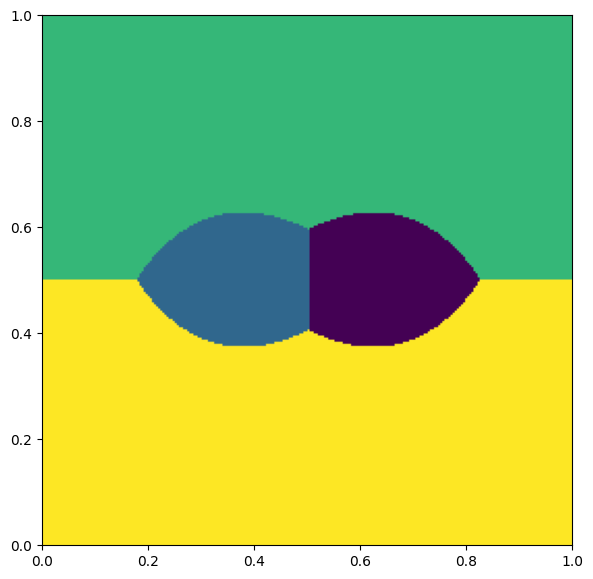}
        \caption{\centering Final configuration \\ (30,000 iterations)}
    \end{subfigure}
    \caption[Evolution of a $(2,2)$-cluster]{Evolution of a $(2,2)$-cluster with a location-dependent $\tau_\mu$. Starting from identical initial data as in Figure~\ref{fig:weak tau_mu}, the adaptive strategy passes through an intermediate configuration (b) before stabilizing to configuration (c).}
    \label{fig:evolution-of-(2,2)}
\end{figure}

\section{Numerical results}
\label{sec:numerical-results}

\subsection{Validation against known results}
\label{subsec:validation}

\subsubsection{The disk}
\label{sec:disk-validation}

We begin by validating our method on the simplest case of the isoperimetric partition problem with a known solution, namely the $(1,1)$-cluster consisting of a single finite region and one unbounded complementary region. 
In this setting, the minimizer is a disk, providing a simple benchmark for assessing numerical convergence. 

We evaluate numerical convergence using different metrics. 
First, we examine convergence of the ADMM iterations by monitoring the computed perimeter over successive iterations. 
This provides a basic check that the ADMM iteration reaches a stable configuration for the discrete minimization problem. 
\begin{figure}[ht]
    \centering
    \includegraphics[width=0.75\linewidth]{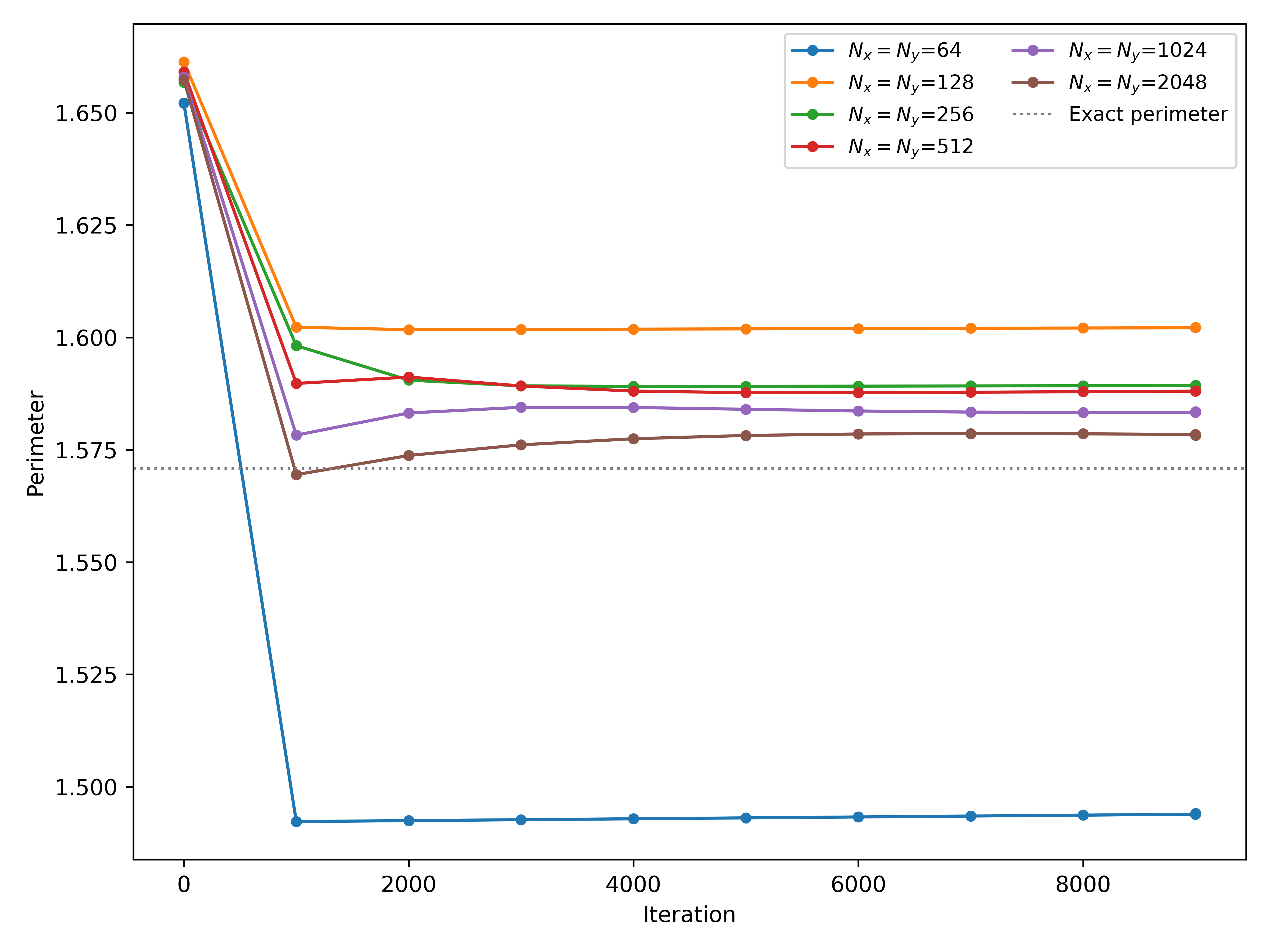}
    \caption{Stabilization of the computed perimeter during ADMM iterations for the disk at increasing grid resolutions.}
    \label{fig:perimeter}
\end{figure}
  Figure~\ref{fig:perimeter} indicates that the ADMM iterations stabilize since the computed perimeter converges over the iterations. 
  We see this happen consistently across all tested grid resolutions, with stabilization occurring after a comparable number of iterations. 
  Moreover, the limiting perimeter depends on the grid resolution: finer discretizations produce perimeter values that more closely approximate the exact value for the disk. 
  
Next, we assess convergence with respect to the perimeter error and the symmetric difference. 
The perimeter error measures the discrepancy between the computed perimeter and the exact perimeter of the disk, providing a quantitative assessment of how well the numerical solution approximates the exact perimeter of the reference solution (the disk).

The symmetric difference measures the geometric discrepancy between the computed region and the exact disk. We extract the computed region from the numerical solution by assigning each grid point to the phase with the maximal value, so that each grid point belongs to exactly one phase, yielding a partition of the domain. For a given phase $i$, we denote the associated region by $\Omega_i$, and let $\chi_{\Omega_i}$ and $\chi_\Omega$ denote the characteristic functions of the computed region and the exact disk (sampled on the grid), respectively. We then define the discrete symmetric difference by 
\[|\Omega_i \Delta\Omega|_h := h^2\sum_{m,n}|\chi_{\Omega_i}(m,n) - \chi_\Omega(m,n)|\,,\]
where pairs $(m,n)$ index grid points and $h$ is the grid spacing. In our implementation, this is computed via a logical exclusive or (XOR) between the corresponding binary masks, followed by a summation over the grid. 

\begin{figure}[ht]
    \centering
    \includegraphics[width=0.8\linewidth]{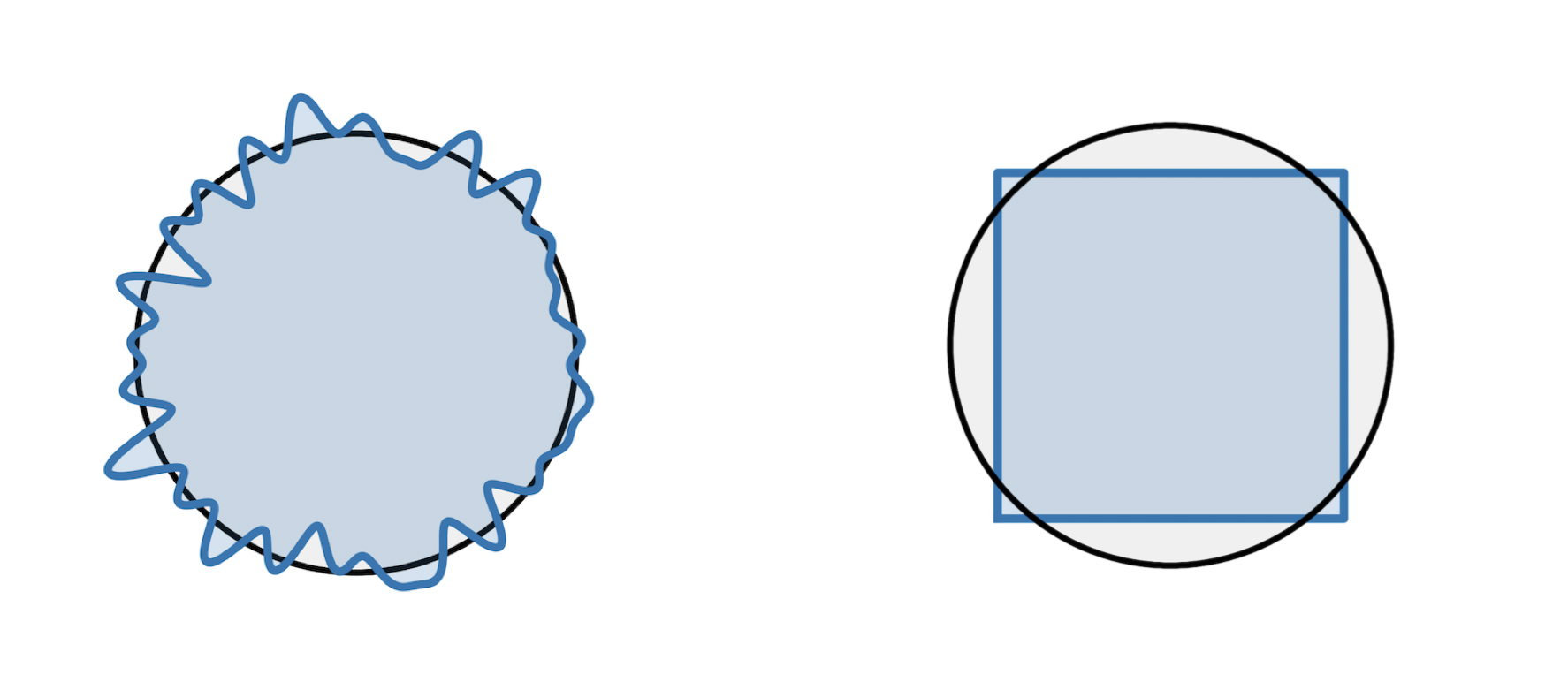}
    \caption{Illustration of complementary convergence measures. 
    The left image shows a region with low symmetric difference but large perimeter error, while the right image shows a region with small perimeter error but large symmetric difference.}
    \label{fig:sym_diff}
\end{figure}

These two metrics provide a more complete assessment of convergence, since agreement in perimeter does not by itself guarantee convergence of the computed regions to the exact minimizer. 
This distinction is illustrated in Figure~\ref{fig:sym_diff}. 

For these experiments, we used a single set of parameters $(\tau_\lambda, \tau_\mu, \tau_\sigma, \tau_\nu, \tau_g, \eta)$ across all grid resolutions, chosen to perform well at the finest resolution, $N = 2048$. 
The consistent convergence observed under grid refinement demonstrates that the method remains stable and accurate without resolution-dependent tuning. 
\begin{figure}[ht]
    \centering
    \begin{subfigure}[b]{0.45\textwidth}
    \centering
    \includegraphics[width=\linewidth]{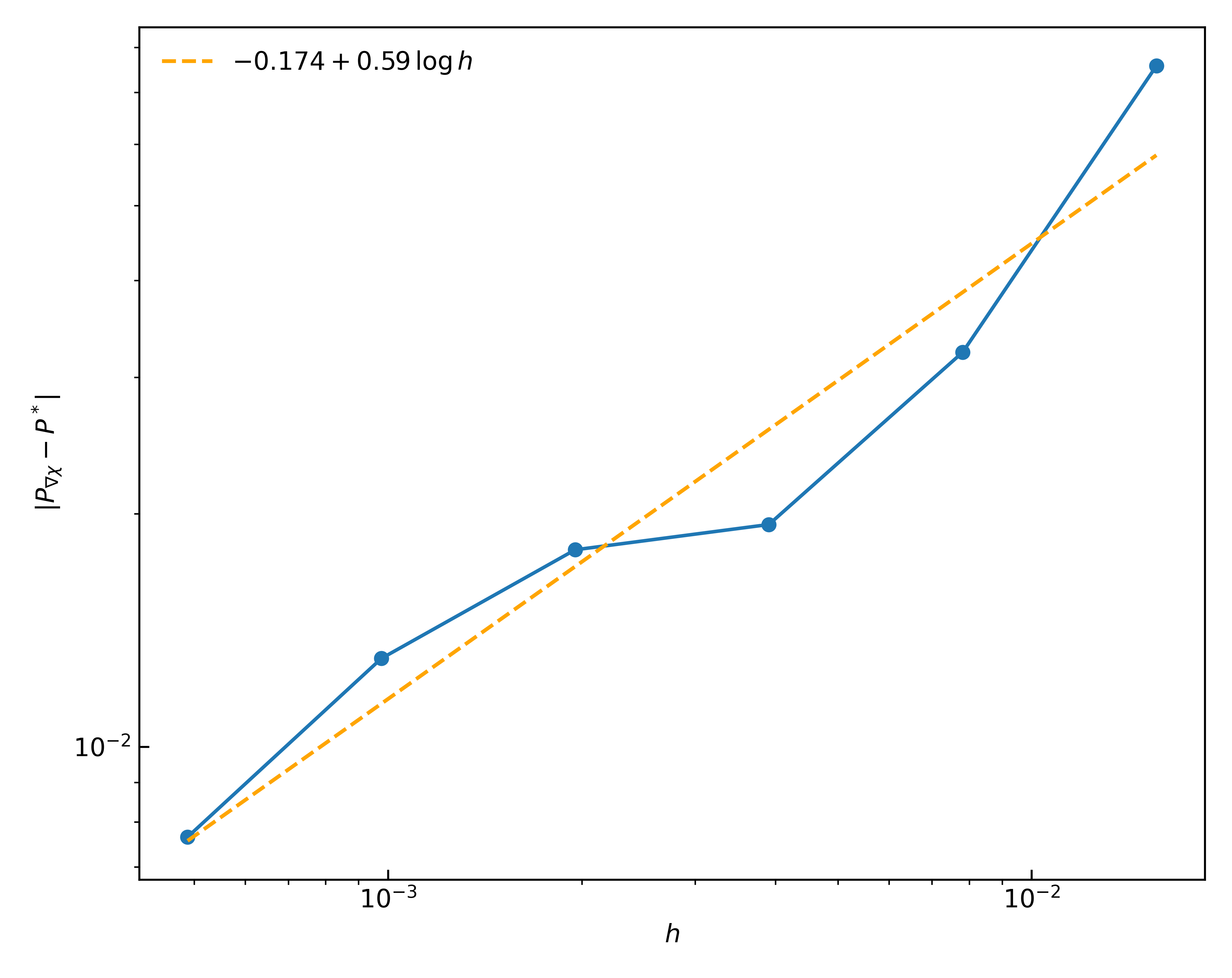}
    \caption{Perimeter error}
    \end{subfigure}
    \begin{subfigure}[b]{0.5\textwidth}
    \centering
    \includegraphics[width=\linewidth]{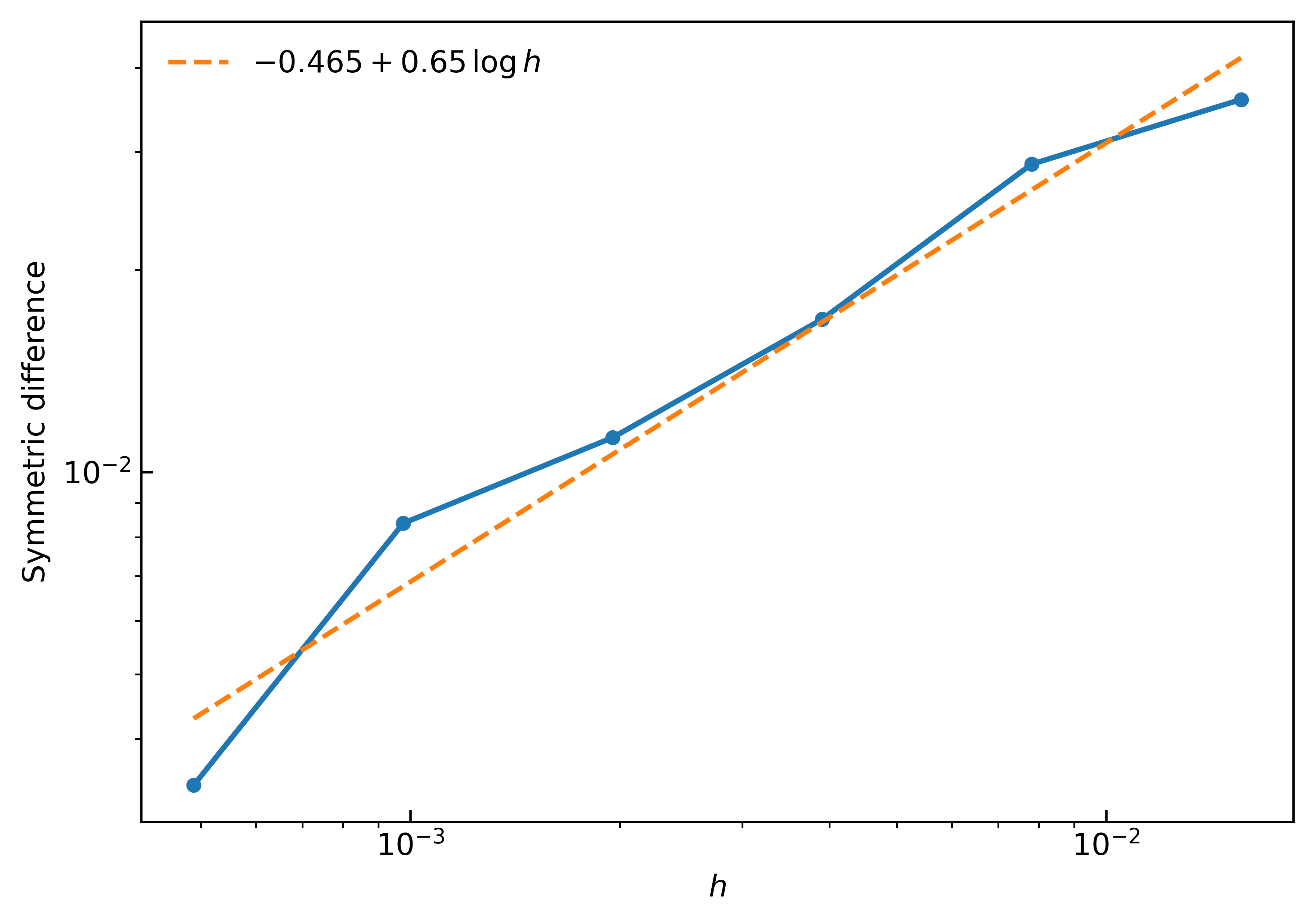}
    \caption{Symmetric difference}
    \end{subfigure}
    \caption{Convergence under grid refinement for the disk benchmark (log-log scale). The dashed lines indicate least-squares fits used to estimate convergence rates.}
    \label{fig:convergence-plot-disk}
\end{figure}

Figure~\ref{fig:convergence-plot-disk} shows convergence under grid refinement for both the perimeter error and the symmetric difference. 
In both cases, the error decreases as the grid is refined, indicating a consistent improvement of the numerical solution at finer resolutions. 
The least-squares fits of the log-log error curves yield comparable convergence rates for the two metrics, with observed slopes of 0.59 and 0.65. 
This is consistent with reported convergence behaviour of standard finite difference discretizations of total variation type energies, which are known to exhibit sublinear rates in the presence of grid anisotropy \cite{CC-TV}.

\subsubsection{Lens cluster}
We next consider a lens cluster configuration, which provides a nontrivial validation test in a multi-region setting with curved interfaces and triple junctions. 
As in the disk benchmark, we assess geometric agreement under grid refinement with the analytic lens cluster described in \cite{ABV}, using the same convergence metrics. We use the same parameters $(\tau_\lambda, \tau_\mu, \tau_g,  \tau_\sigma, \tau_\nu, \eta)$ across resolutions, selected based on performance (accuracy and stability) at the finest grid, $N=1024$; due to the computational cost, we do not consider finer grids. The stopping criterion described in Section~\ref{subsec:stopping-criteria} is also kept fixed across all resolutions.  

\begin{figure}[ht]
    \centering
    \begin{subfigure}{0.3\linewidth}
        \centering
        \includegraphics[width=\linewidth]{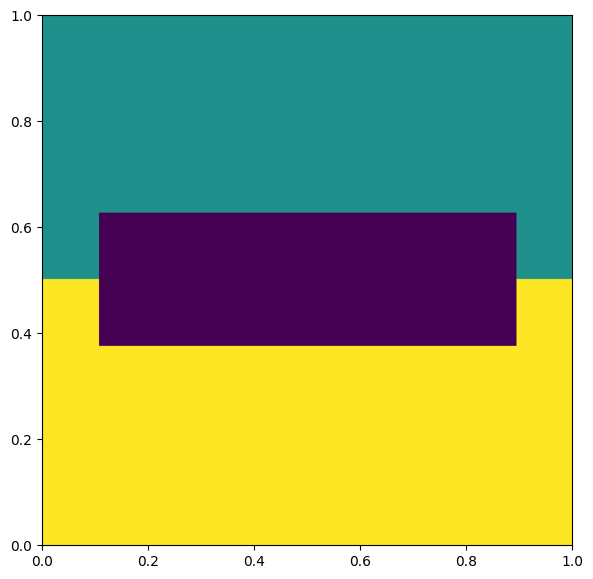}
        \caption{Rectangular initialization}
    \end{subfigure}
    \centering
    \begin{subfigure}{0.3\linewidth}
        \centering
        \includegraphics[width=\linewidth]{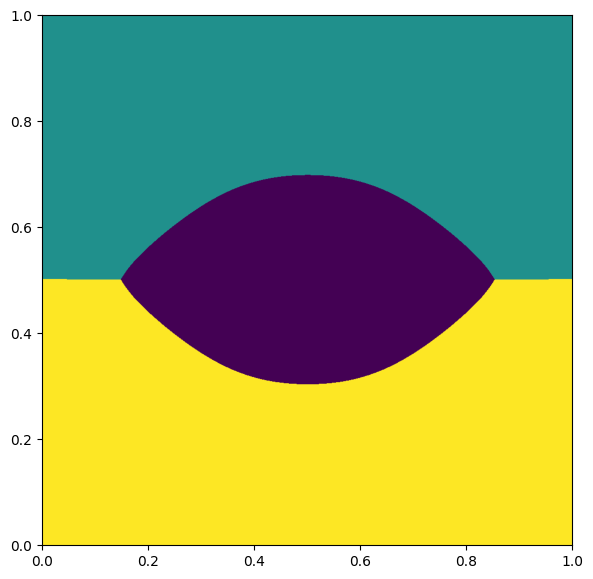}
        \caption{Numerical solution}
    \end{subfigure}
    \centering
    \begin{subfigure}{0.3\linewidth}
        \centering
        \includegraphics[width=\linewidth]{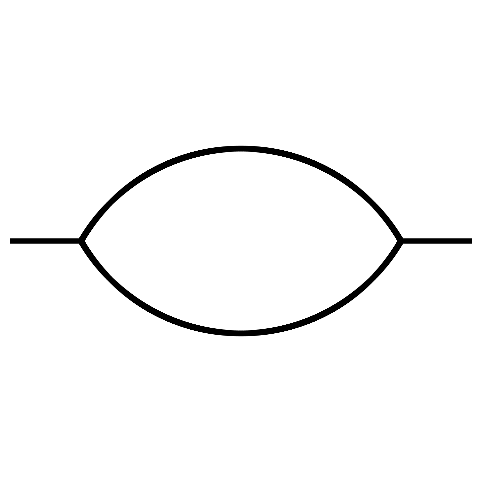}
        \caption{Analytic lens cluster}
    \end{subfigure}
    \caption[Comparison of analytic and numerical lens cluster]{Rectangular initialization (a),  numerical solution (b), and analytic lens cluster (c), adapted from \cite{ABV}, at grid resolution $N = 1024$. Starting from a coarse initial configuration, the method recovers curved interfaces and triple junctions in agreement with the analytic solution.}
    \label{fig:lc_numerical}
\end{figure}

Before assessing numerical convergence, we present a qualitative comparison between the analytic lens cluster and a representative numerical configuration obtained from the ADMM iteration. As shown in Figure~\ref{fig:lc_numerical}, the numerical solution reproduces the main geometric features of the analytic lens cluster, including curved arcs and triple junctions. 

\begin{figure}[ht]
    \centering
    \begin{subfigure}[b]{0.49\textwidth}
    \centering
    \includegraphics[width=\linewidth]{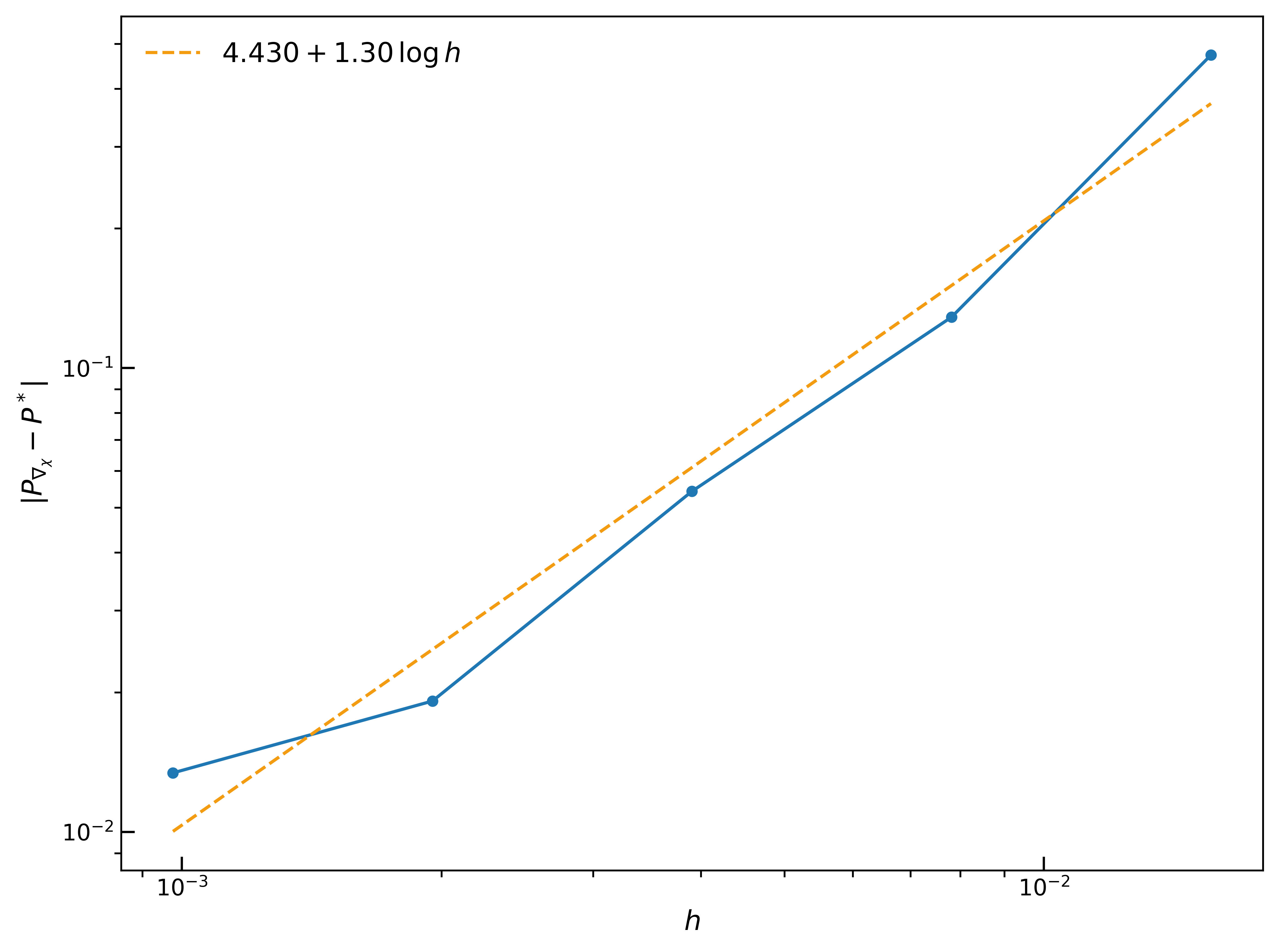}
    \caption{Perimeter error}
    \end{subfigure}
    \begin{subfigure}[b]{0.49\textwidth}
    \centering
    \includegraphics[width=\linewidth]{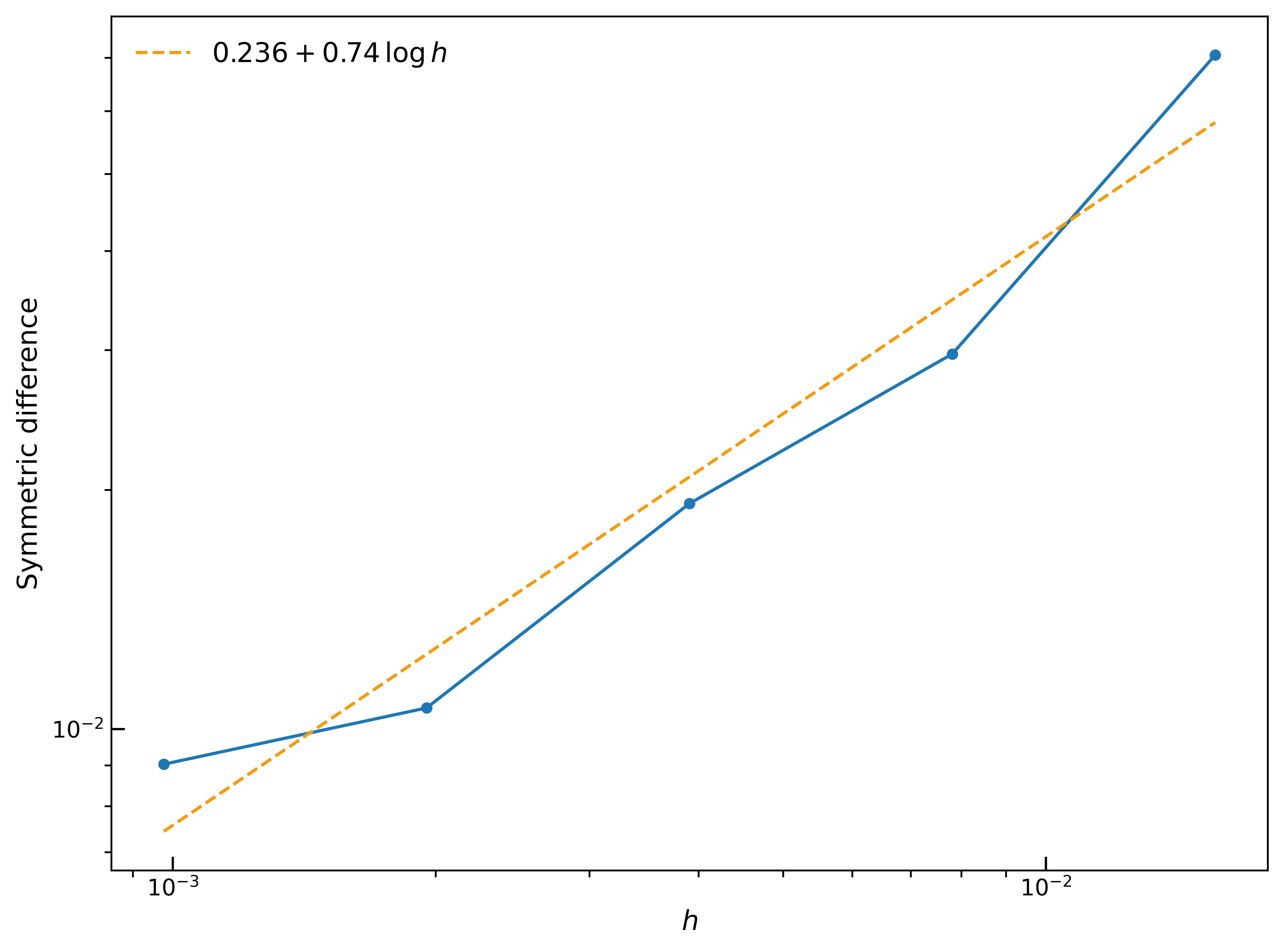}
    \caption{Symmetric difference}
    \end{subfigure}
    \caption[Convergence plot under grid refinement for the lens cluster]{Convergence under grid refinement for the lens cluster (log-log scale). The dashed lines indicate least-squares fits used to estimate convergence rates.}
    \label{fig:convergence-plot-lens}
\end{figure}

To quantify this agreement, we compute both the perimeter error and the symmetric difference between the numerical and analytic lens cluster. The analytic perimeter is computed from the known geometry of the lens as the sum of two circular arcs of equal radius, while the numerical perimeter is obtained by computing the discrete TV of the characteristic function of the finite region. We compute the perimeter error and plot it on a log-log scale, as shown in Figure~\ref{fig:convergence-plot-lens}(a). 

The second metric, the symmetric difference, is computed using the same definition as in Section~\ref{sec:disk-validation}. We additionally minimize the symmetric difference over translation of the analytically constructed lens cluster to account for possible shifts between the lens and the numerical configuration.

In Figure~\ref{fig:convergence-plot-lens}, both the perimeter error and the symmetric difference decrease as the grid is refined. 
The least-squares fitted slopes of the log-log error curves are approximately $1.30$ and $0.74$, respectively, providing evidence that the numerical solution converges toward the analytic lens cluster as $h\rightarrow 0$. 

Together, the results from both validation cases indicate that the discrete formulation produces increasingly accurate geometric approximations of the analytic minimizer under grid refinement. Across numerical simulations, the method produces geometries whose overall shape is relatively insensitive to small parameter variations. These findings suggest that the proposed numerical approach can reproduce known locally minimizing cluster configurations.

\subsection{Extension to three dimensions}
\label{sec:3d}
We demonstrate that our numerical approach extends naturally to three dimensions, with the augmented Lagrangian formulation, ADMM splitting, and update steps remaining unchanged. The extension consists simply of defining the characteristic functions on a three-dimensional periodic domain and using the corresponding three-dimensional gradient and divergence operators.
The variables $p_i$ are three-component vector fields, and the total variation is computed using the Euclidean norm in $\R^3$. 
Moreover, the Poisson equation arising in the $\chi_i$ update is solved efficiently using three-dimensional FFTs, with the volume constraints enforced by fixing the zero Fourier modes, exactly as in the two-dimensional case. 

\begin{figure}[ht]
    \centering
    \begin{subfigure}[t]{0.48\textwidth}
        \centering
        \includegraphics[width=0.9\linewidth]{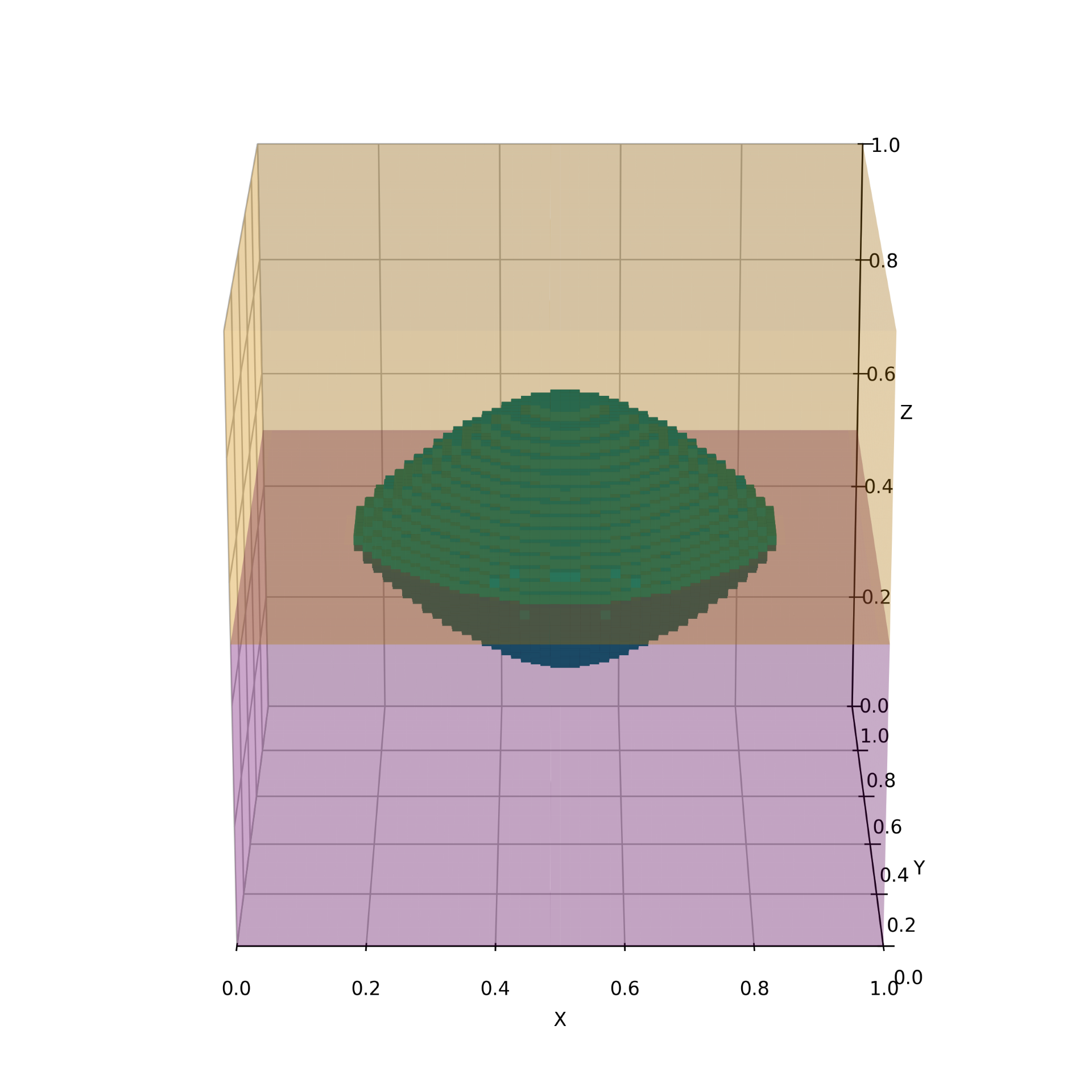}
        \caption{\centering Voxel rendering of the three-dimensional lens cluster.}
    \end{subfigure}
    \begin{subfigure}[t]{0.48\textwidth}
        \centering
        \includegraphics[width=0.63\linewidth]{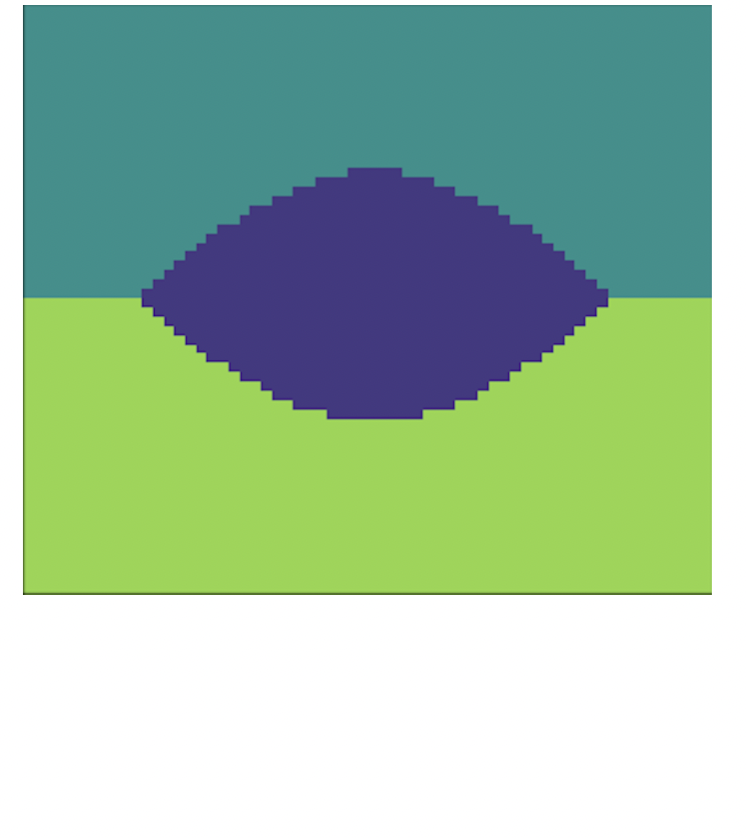}
        \caption{Planar slice through the same configuration.}
    \end{subfigure}
    \caption{Three-dimensional lens cluster computed using our numerical approach on a $64\times64\times 64$ grid after 15,000 iterations.} 
    \label{fig:lens3d}
\end{figure}

We illustrate this extension with a three-dimensional lens cluster. 
This example demonstrates that the method produces stable and geometrically meaningful configurations in three dimensions (see Figure~\ref{fig:lens3d}). 

\section{Conjectures}
\label{sec:conjectures}
In this section, we use the numerical framework validated in Section~\ref{sec:numerical-results} to investigate the partitioning problem introduced in Section~\ref{sec:formulation} and to formulate conjectures suggested by the numerical results. The validation in Section~\ref{sec:numerical-results} demonstrates that the method reliably reproduces known minimizers, which provides confidence in its application to unknown cases.

\subsection{Numerical experiments with three, four and five finite bubbles}
\label{subsec:conj-num}

We first consider the $(3,2)$-cluster, consisting of three proper chambers of equal prescribed volume and two improper chambers, for which the numerical results consistently produce the same qualitative configuration. 

\begin{figure}[ht]
    \centering
    \begin{subfigure}{0.3\linewidth}
        \centering
        \includegraphics[width=\linewidth]{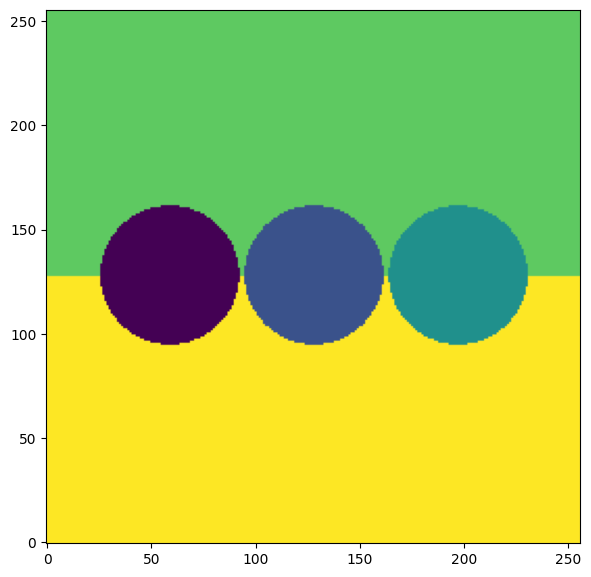}
        \caption{Initial configuration I}
    \end{subfigure}
    \begin{subfigure}{0.3\linewidth}
        \centering
        \includegraphics[width=\linewidth]{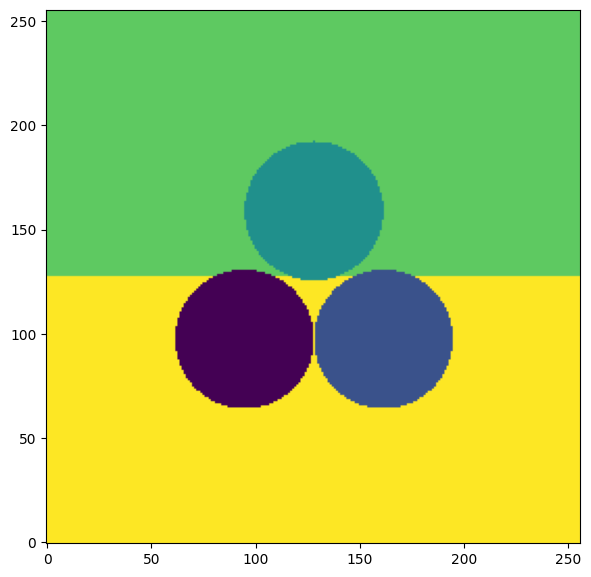}
        \caption{Initial configuration II}
    \end{subfigure}
    \begin{subfigure}{0.3\linewidth}
        \centering
        \includegraphics[width=\linewidth]{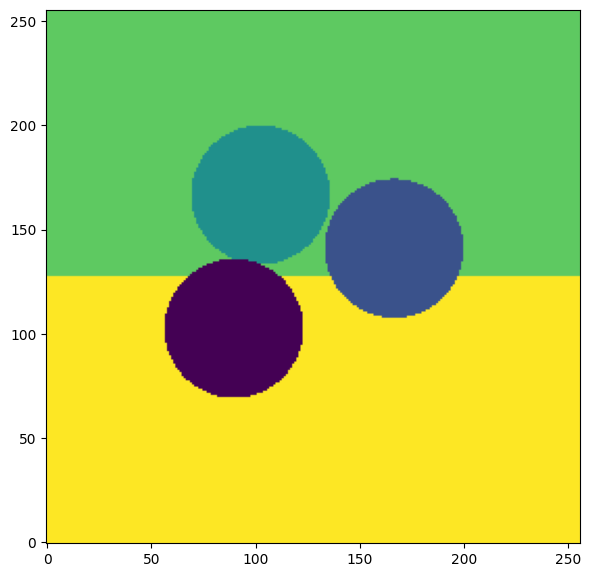}
        \caption{Initial configuration III}
    \end{subfigure}
  
    \begin{subfigure}{0.3\linewidth}
        \centering
        \includegraphics[width=\linewidth]{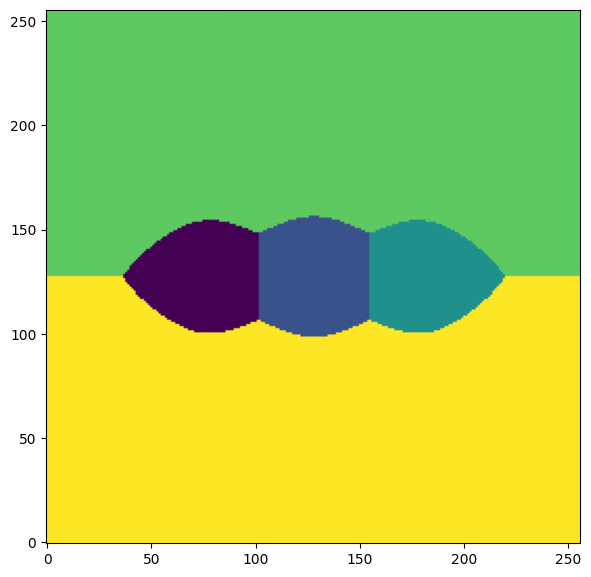}
        \caption{Final configuration I}
    \end{subfigure}
    \begin{subfigure}{0.3\linewidth}
        \centering
        \includegraphics[width=\linewidth]{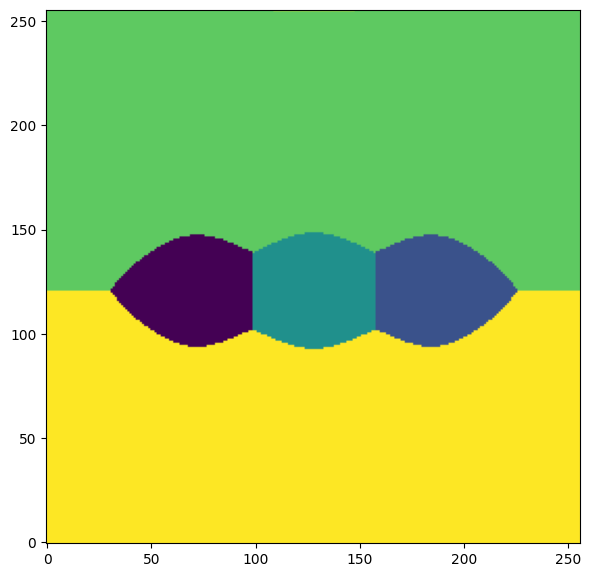}
        \caption{Final configuration II}
    \end{subfigure}
    \begin{subfigure}{0.3\linewidth}
        \centering
        \includegraphics[width=\linewidth]{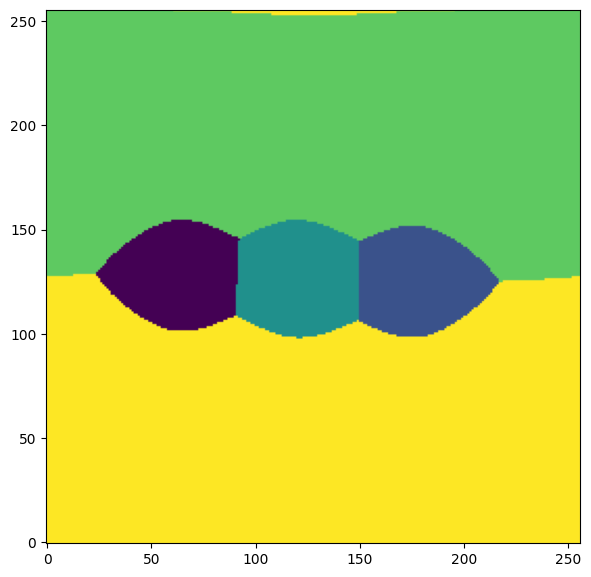}
        \caption{Final configuration III}
    \end{subfigure}

      \caption[Numerical minimizers for the the $(3,2)$-cluster]{Initial partitions (top row) and corresponding locally minimizing partitions obtained by the numerical method (bottom row) computed on a $256\times 256$ grid for the $(3,2)$-cluster.}
    \label{fig:(3,2)-cluster}
\end{figure}

All simulations were carried out using the same spatially uniform parameters and discretization on a $256 \times 256$ grid. 
For these initializations, the method consistently produces configurations shown in \autoref{fig:(3,2)-cluster}, indicating robustness with respect to initialization and supporting its interpretation as a candidate locally minimizing partition for the $(3,2)$-cluster. 
Notably, the same symmetric configuration emerges even from asymmetric initializations, suggesting that the observed symmetry is not imposed by the initialization or grid alignment, but is a feature of the locally minimizing configuration selected by the numerical scheme.

We next consider the $(4,2)$-cluster with four proper chambers of equal volume. 
In this case, different initializations lead to distinct locally minimizing configurations. 
Among these candidates, we compare the corresponding perimeters and base the conjecture below on the configuration with the lowest observed numerical total perimeter. 
\begin{figure}[ht]
    \centering
    \begin{subfigure}{0.3\linewidth}
        \centering
        \includegraphics[width=\linewidth]{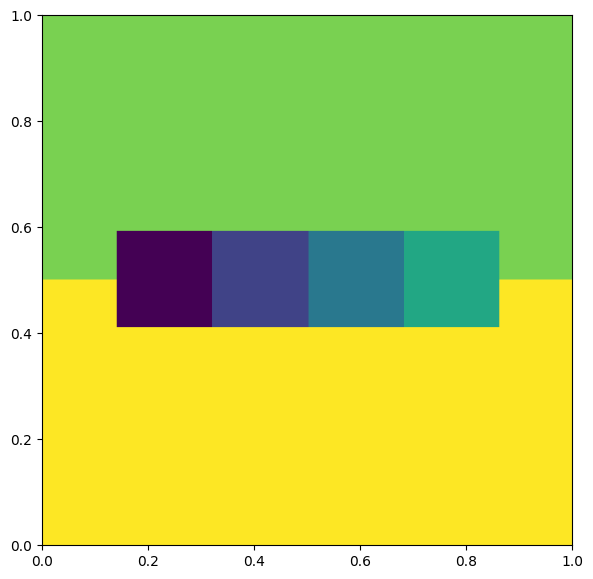}
        \caption{Initial configuration I}
    \end{subfigure}
    \begin{subfigure}{0.3\linewidth}
        \centering
        \includegraphics[width=\linewidth]{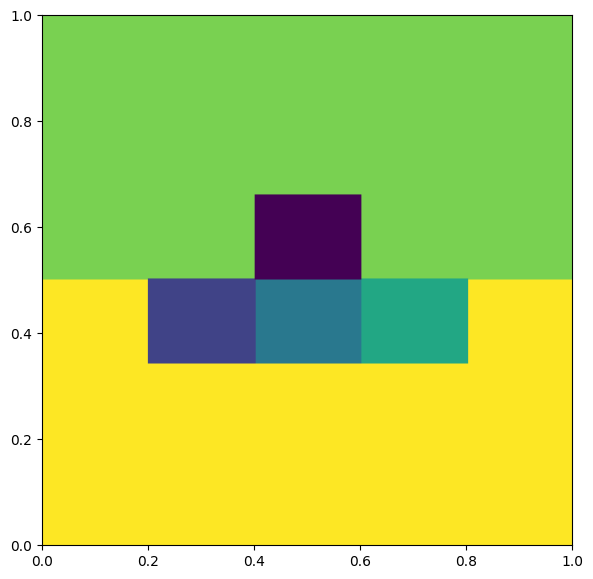}
        \caption{Initial configuration II}
    \end{subfigure}

    \begin{subfigure}{0.3\linewidth}
        \centering
        \includegraphics[width=\linewidth]{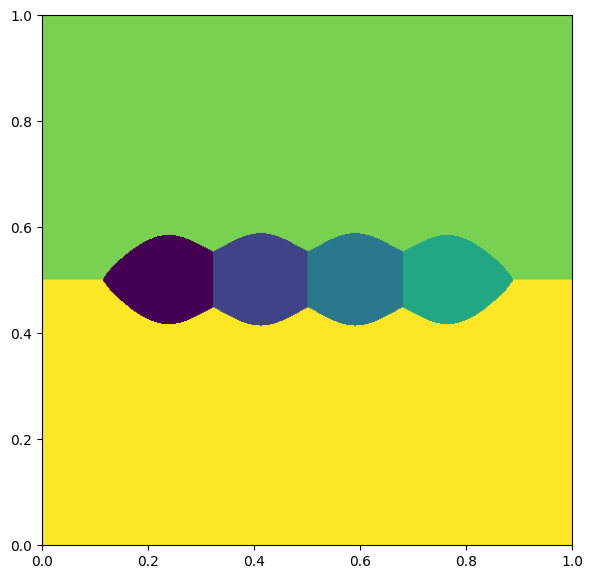}
        \caption{Final configuration I}
    \end{subfigure}
    \begin{subfigure}{0.3\linewidth}
        \centering
        \includegraphics[width=\linewidth]{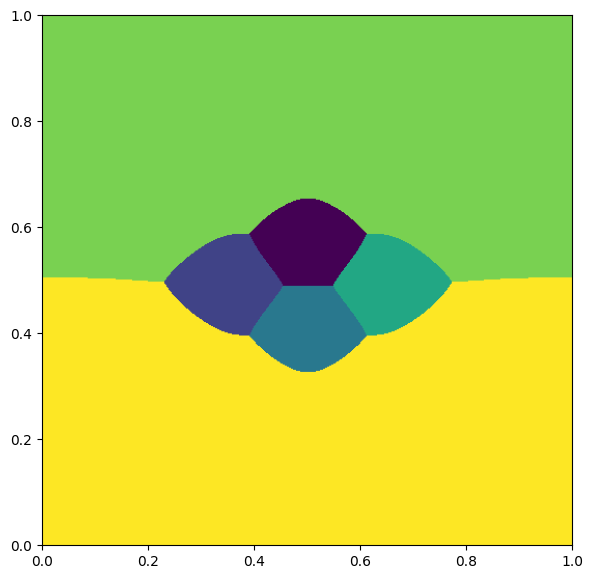}
        \caption{Final configuration II}
    \end{subfigure}
    \caption[Numerical minimizers for the the $(4,2)$-cluster]{Initial partitions (top row) and the corresponding locally minimizing partitions obtained by the numerical method (bottom row) computed on a $512\times 512$ grid for the $(4,2)$-cluster after 20,000 iterations. Configuration (d) seems to be a natural candidate in view of the standard quadruple bubble \cite{PT}. The configuration (c) in which the proper chambers line up as a caterpillar has lower perimeter according to our numerics.}
    \label{fig:(4,2)-cluster}
\end{figure}
To compare the configurations in Figure~\ref{fig:(4,2)-cluster}, we compute the total cluster perimeter on the computational domain $[0,1]^2$. We do this by computing the total variation of the characteristic functions $\chi_i$ representing the chambers once the ADMM iterations have stabilized. The resulting perimeter values for the two configurations of the $(4,2)$-cluster are  $2.3455271524$ for configuration I ($4-$caterpillar, Figure~\ref{fig:(4,2)-cluster}(c)) and $2.3581892118$ for configuration II (quadruple bubble cluster, Figure~\ref{fig:(4,2)-cluster}(d)).
The conjecture that the caterpillar configuration is the local minimizer for the $(4,2)$-cluster is supported by the computations in Section~\ref{subsec:analytical-4-2}.

We next consider the $(4,1)$-cluster with unequal volumes. The four-bubble problem for four regions with equal finite volumes has been rigorously resolved in \cite{PT}, while the case of unequal volumes remains open. Here, we examine three cases: (a) one large and three equal smaller chambers, (b) two large and two small chambers, and (c) three large and one smaller chamber. The resulting numerical configurations are shown in Figure~\ref{fig:(4,1)-cluster-unequal}. Note that the spatial arrangement of the chambers depends on the initialization; for example, a larger chamber initialized on the left (or right) remains in that position. However, the resulting configurations appear to be equivalent up to translation and rotation and exhibit the same geometric structure. 

We next consider the $(5,1)$-cluster with equal volumes. Similar to the $(4,2)$-cluster, different initializations yield distinct final configurations, see Figure~\ref{fig:(5,1)-cluster}.
We conjecture that configuration I (Figure~\ref{fig:(5,1)-cluster} (d)) is the local minimizer, as it has smaller perimeter than configurations II (Figure~\ref{fig:(5,1)-cluster} (e)) and II' (Figure~\ref{fig:(5,1)-cluster} (f)). Note that the central chamber in the final configurations II and II' is not exactly a square, since this would violate the $120^\circ$ angle conditions at triple junctions. As the code initially outputted a square central chamber, we increased the number of iterations to 50000 in this example. Figures~\ref{fig:(5,1)-cluster}~(e) and~\ref{fig:(5,1)-cluster}~(f) are identical up to a rotation, which is a good indication of the convergence of the algorithm. The resulting total perimeter is only $0.35\%$ smaller than for the configuration with a square chamber, which explains why this configuration was difficult to capture.


\begin{figure}[ht]
    \centering
    \begin{subfigure}{0.3\linewidth}
        \centering
        \includegraphics[width=\linewidth]{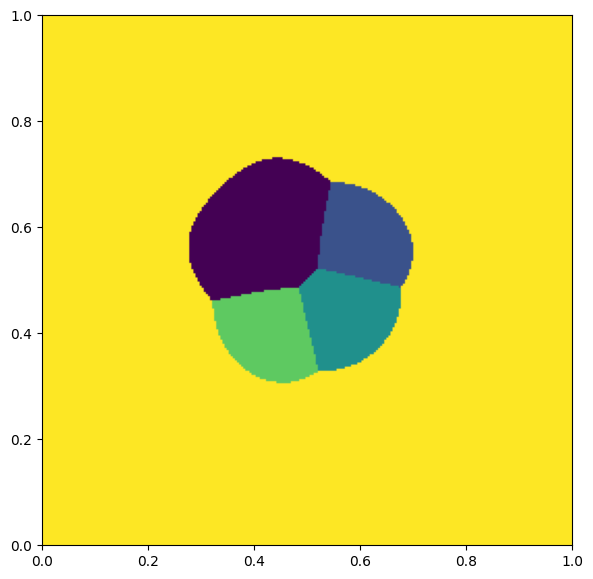}
        \caption{}
    \end{subfigure}
    \begin{subfigure}{0.3\linewidth}
        \centering
        \includegraphics[width=\linewidth]{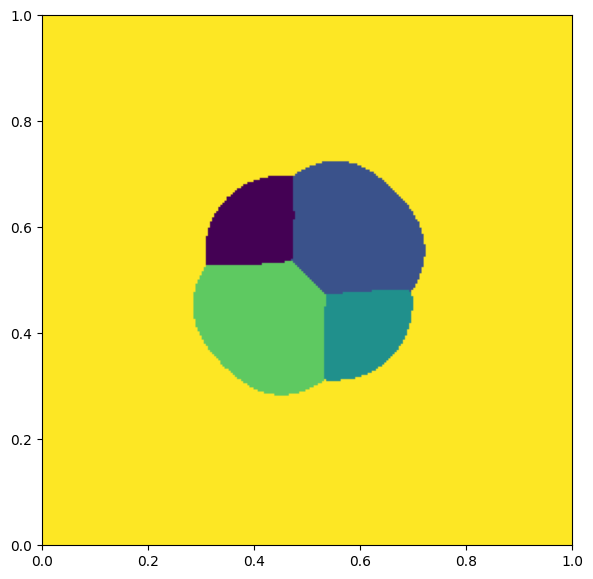}
        \caption{}
    \end{subfigure}
    \begin{subfigure}{0.3\linewidth}
        \centering
        \includegraphics[width=\linewidth]{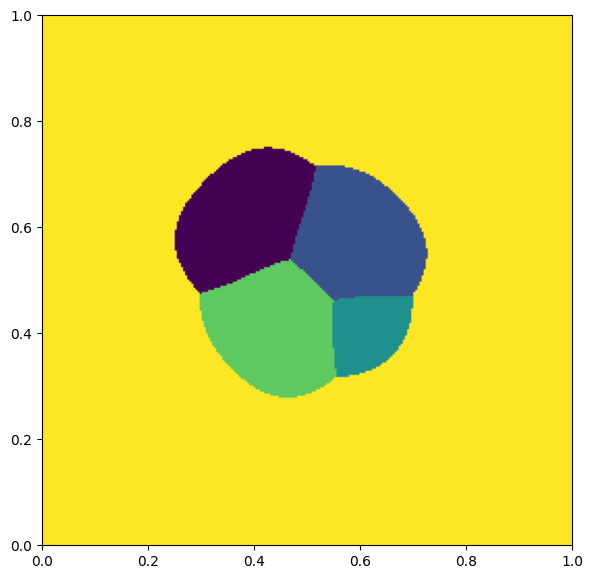}
        \caption{}
    \end{subfigure}
    \caption[Numerical minimizers for the the $(4,1)$-cluster with unequal volumes]{Locally minimizing partitions obtained by the numerical method on a $256\times 256$ grid for the $(4,1)$-clusters with unequal chamber volumes.}
    \label{fig:(4,1)-cluster-unequal}
\end{figure}

\begin{figure}[ht!]
    \centering
    \begin{subfigure}{0.3\linewidth}
        \centering
        \includegraphics[width=\linewidth]{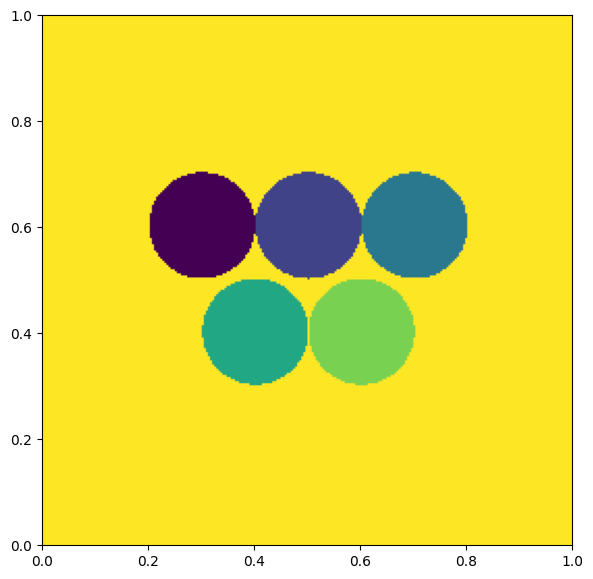}
        \caption{Initial configuration I}
    \end{subfigure}
    \begin{subfigure}{0.3\linewidth}
        \centering
        \includegraphics[width=\linewidth]{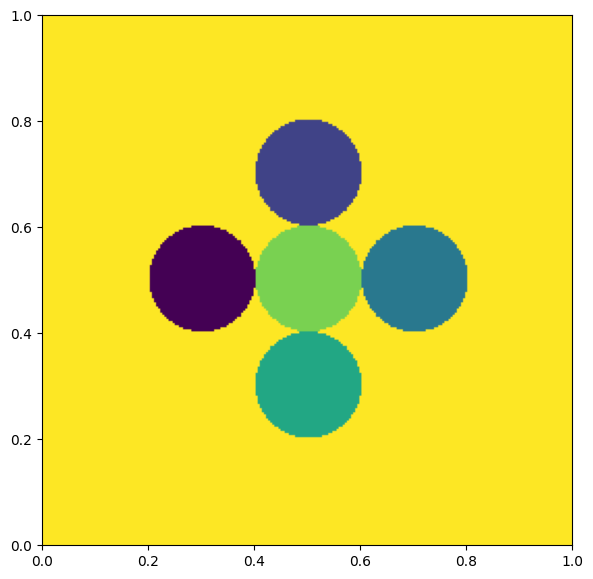}
        \caption{Initial configuration II}
    \end{subfigure}
    \begin{subfigure}{0.3\linewidth}
        \centering
        \includegraphics[width=\linewidth]{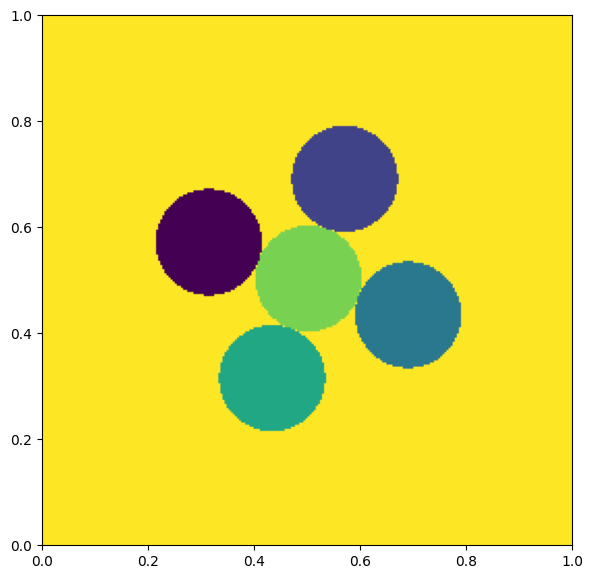}
        \caption{Initial configuration II'}
    \end{subfigure}

    \begin{subfigure}{0.3\linewidth}
        \centering
        \includegraphics[width=\linewidth]{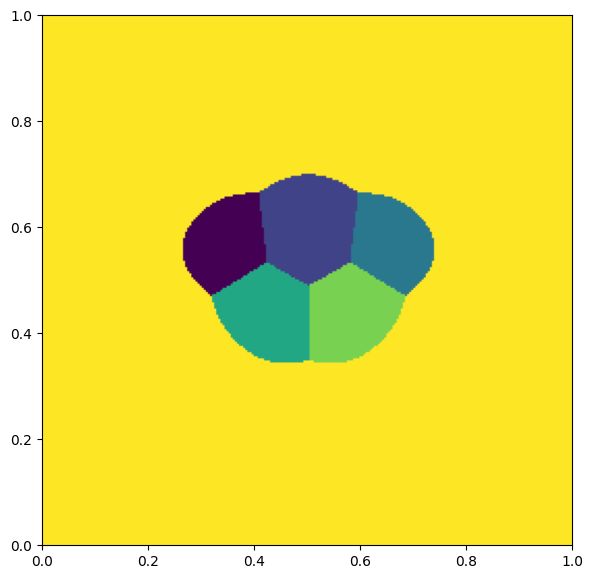}
        \caption{Final configuration I}
    \end{subfigure}
    \begin{subfigure}{0.3\linewidth}
        \centering
        \includegraphics[width=\linewidth]{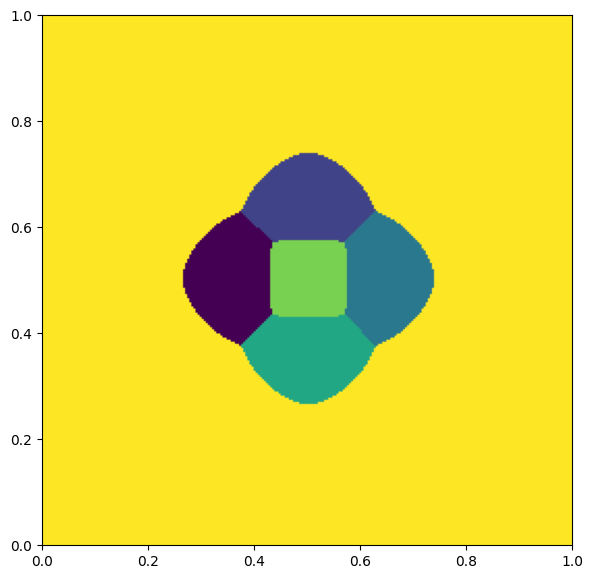}
        \caption{Final configuration II}
    \end{subfigure}
    \begin{subfigure}{0.3\linewidth}
        \centering
        \includegraphics[width=\linewidth]{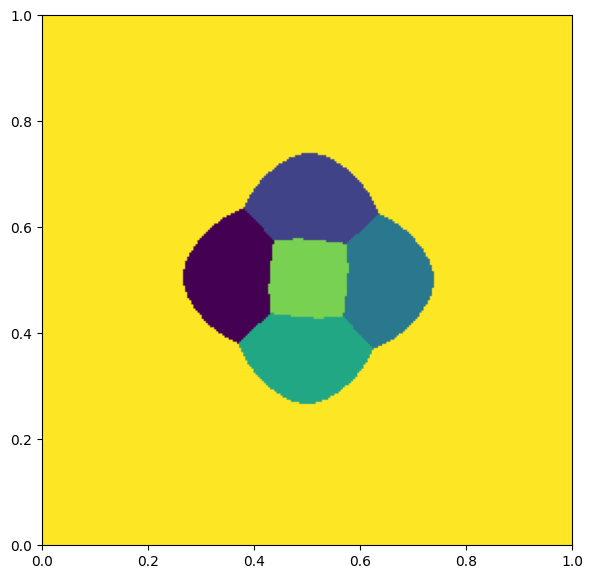}
        \caption{Final configuration II'}
    \end{subfigure}
    \caption[Numerical minimizers for the the $(5,1)$-cluster]{Initial partitions (top row) and the corresponding locally minimizing partitions obtained by the numerical method (bottom row) on a $256 \times 256$ grid for the $(5,1)$-cluster with equal chamber volumes after 50,000 iterations, showing two distinct configurations up to rotations.}
    \label{fig:(5,1)-cluster}
\end{figure}

\subsection{A rigorous comparison
for the \texorpdfstring{$(4,2)$}{(4,2)}-cluster}
\label{subsec:analytical-4-2}

The solutions (c) and (d) in Figure~\ref{fig:(4,2)-cluster} seem to correspond to two local minimizers with similar values of the total perimeter. In order to compare these solutions, we propose in this section a computation of the perimeters based on analytical considerations rather than the numerical algorithm.
We use the following properties of local minimizers:

\begin{enumerate}
\item The interfaces are arcs of circle or straight lines (see e.g. \cite[Corollary~17.14]{Maggi}); we denote by $r$ the curvature radii, which can be positive, negative, or infinite in the case of straight lines.
\item At intersection points, three interfaces meet at angles of $2\pi/3$ (see e.g. \cite{Taylor76}).
\item Around an intersection point, the curvature radii $r_1$, $r_2$, $r_3$ of the three interfaces satisfy (see e.g. \cite{Bleicher})
\[
\frac{1}{r_1}+\frac{1}{r_2}+\frac{1}{r_3}=0.
\]
\end{enumerate}

The first two properties are proven to hold in the case of $M=1$ unbounded domain in \cite[Theorem 2.3]{Morgan}.
The third property corresponds to an equilibrium of pressures, which are the Lagrange multipliers for the volume constraints. The difference of pressures between two adjacent bubbles is inversely proportional to the curvature radius of the interface, hence summing over the three interfaces around an intersection gives the above equation, see also \cite[Theorem~4.1]{NPT23}.

\paragraph{$4-$caterpillar:}
With these assumptions, \autoref{fig:(4,2)-cluster} (c) can be represented as follows:

\tikzmath{
\h=0.367483149484103;
\j=0.380329582959455;
\k=1.06072087149125;
\l=1.30789941161454;
\thet=1.387755168735417; 
\r1=1.03907974426671;
\r2=0.972484689747720;
\r3=15.1736363912451;
}

\begin{figure}[ht]
\centering
\begin{tikzpicture}[scale=2.3]
\draw (0,-\j)--(0,\j);
\draw (\k,\h) arc (180-\thet:180+\thet:\r3);
\draw (\k,\h) arc (60-\thet:120:\r1);
\draw (0,-\j) arc (240:300+\thet:\r1);
\draw (\k+\l,0) arc (30:120-\thet:\r2);
\draw (\k,-\h) arc (240+\thet:330:\r2);
\draw(\k+\l,0)--(3,0);
\draw (-\k,-\h) arc (-\thet:\thet:\r3);
\draw (-\k,-\h) arc (240-\thet:300:\r1);
\draw (0,\j) arc (60:120+\thet:\r1);
\draw (-\k-\l,0) arc (210:300-\thet:\r2);
\draw (-\k,\h) arc (60+\thet:150:\r2);
\draw(-\k+-\l,0)--(-3,0);

\draw[ultra thin, <->] (\k+0.05,0) -- node[right] {\tiny $h$} (\k+0.05,\h);
\draw[ultra thin, <->] (0.05,0) -- node[right] {\tiny $j$} (0.05, \j);
\draw[ultra thin, <->] (0,-0.0) -- node[below] {\tiny $k$} (\k,-0.0);
\draw[ultra thin, <->] (\k,-0.0) -- node[below] {\tiny $\ell$} (\k+\l,-0.0);
\node at (0.5,0.4) {\tiny $r_1$};
\node at (0.5,0.6) {\tiny $\frac{\pi}{3}+\theta$} ;
\node at (1.7,0.35) {\tiny $r_2$};
\node at (1.9, 0.55) {\tiny $\frac{\pi}{2}-\theta$};
\node at (1.15,-0.2) {\tiny $r_3$};
\node at (0.97,-0.19) {\tiny $2\theta$};
\node at (\k,\h) {\tiny $\bullet$};
\node at (\k,\h+0.15) {\tiny $B$};
\node at (\k,-\h) {\tiny $\bullet$};
\node at (\k,-\h-.15) {\tiny $D$};
\node at (0,\h) {\tiny $\bullet$};
\node at (0,\h+.15) {\tiny $A$};
\node at (\k+\l,0) {\tiny $\bullet$};
\node at (\k+\l+.1,.1) {\tiny $C$};
\node at (0,0) {\tiny $\bullet$};
\node at (-.15, 0) {\tiny $O$};
\end{tikzpicture}
\end{figure}

In the above figure, the intersection points $A$, $B$ and $C$ have coordinates $(0,j)$, $(k,h)$ and $(k+\ell,0)$, respectively. As the configuration is symmetric with respect to the horizontal and vertical axes, the other intersection points have similar coordinates, up to sign changes; for instance, $D$ is located at $(k,-h)$. In addition, the middle interface, starting at $A$ and passing through the origin $O$, is perfectly vertical. In contrast, the arc joining $B$ to $D$ is slightly curved towards $O$.

We denote by $r_1, r_2, r_3>0$ the curvature radii of the circular arcs $\frownarc{AB}$, $\frownarc{BC}$ and $\frownarc{DB}$, counted positively by choice of orientation. Finally, we let $\theta>0$ be the small angle such that arc $\frownarc{DB}$ leaves $D$ in direction $\frac\pi 2+\theta$ and reaches $B$ in direction $\frac \pi 2-\theta$. By property~2, arc~$\frownarc{AB}$ leaves $A$ in direction $\frac\pi 6$ and reaches $B$ in direction $-\frac \pi 6-\theta$. In the same way, arc~$\frownarc{BC}$ leaves $B$ in direction $\frac \pi 6-\theta$ and reaches $C$ in direction $-\frac\pi 3$. Taking differences between initial and final direction, the three arcs have central angles of $2\theta$, $\frac \pi 3+\theta$ and $\frac \pi 2-\theta$, which are reported on the figure.

\begin{figure}[ht]
\centering
\begin{tikzpicture}[scale=2.3]
\filldraw[fill = blue!30!white, draw = none] (1.414/2-.542,1.414/2+.542)--(1.414/2-.69,1.414/2+.69)--(1.414/2-.542-0.1414*1.732*3/4,1.414/2+.542-0.1414*3/4)--cycle;
\filldraw[fill = blue!30!white, draw = none] (1.414/2-.69,1.414/2+.69) arc (135:210:0.21);
\filldraw[fill = red!30!white, draw = none] (0,0)--(.4,0)--(.1414*2,.1414*2)--cycle;
\filldraw[fill = red!30!white, draw = none] (.4,0) arc (0:45:.4);
\filldraw[fill = violet!30!white, draw = none] (0,0)--(.3,0)--(-.15,.1732*3/2)--cycle;
\filldraw[fill = violet!30!white, draw = none] (.3,0) arc (0:120:.3);
\draw(0,0)--(1.414/2,1.414/2)--(1.414/2-.7,1.414/2+.7);
\draw(0,0)--(-1/2,1.732/2)--(-1/2+1.732/2,1.732/2+1/2);
\draw (1.414/2,1.414/2) arc (45:120:1);
\draw[ultra thin, dashed] (1.414/2,1.414/2)--(.9,1.414/2);
\draw[ultra thin, dashed] (-1/2,1.732/2)--(.9,1.732/2);
\draw[ultra thin, <->] (.95,1.414/2)--(.95,1.732/2);
\node at (1.7, 0.785) {$r(\sin(\beta)-\sin(\alpha))$};
\draw[ultra thin, dashed] (1.414/2,1.414/2)--(1.414/2,-.1);
\draw[ultra thin, dashed] (-1/2,1.732/2)--(-1/2,-.1);
\draw[ultra thin, <->] (1.414/2,-.15)--(-1/2,-.15);
\node at (1.5, -.15) {$r(\cos(\alpha)-\cos(\beta))$};
\node at (-.2,.55) {$r$};
\node at (.5, .2) {\color{red} $\alpha$};
\node at (.2, .4) {\color{violet} $\beta$};
\node at (-.3, 1.3) {\color{blue} $\beta-\alpha$};
\node at (0,0) {\tiny$\bullet$};
\node at (-.1,0) {$z$};
\end{tikzpicture}
\end{figure}

Given an arc of circle of radius $r$, going from $z+re^{i\alpha}$ to $z+re^{i\beta}$ in the complex plane, the horizontal and vertical signed distances between the endpoints are
\[
\Re(re^{i\alpha}-re^{i\beta})=r(\cos(\alpha)-\cos(\beta))\quad\text{et}\quad \Im(re^{i\beta}-re^{i\alpha})=r(\sin(\beta)-\sin(\alpha)).
\]
This gives equations for $k$ and $j-h$ as  functions of $r_1$ :
\[
k=r_1\Big(\cos\big(\frac{\pi}{3}-\theta\big)-\cos\big(\frac{2\pi}{3}\big)\Big),\quad j-h=r_1\Big(\sin\big(\frac{2\pi}{3}\big)-\sin\big(\frac{\pi}{3}-\theta\big)\Big).
\]
We also have equations for $\ell$ and $h$ as  functions of $r_2$ :
\[
\ell=r_2\Big(\cos\big(\frac{\pi}{6}\big)-\cos\big(\frac{2\pi}{3}-\theta\big)\Big),\quad h=r_2\Big(\sin\big(\frac{2\pi}{3}-\theta\big)-\sin\big(\frac{\pi}{6}\big)\Big),
\]
as well as an equation for $h$ as a function of $r_3$ :
\[
h=r_3\sin(\theta).
\]
Given the orientations of the arcs, the pressure equilibrium writes:
\[
\frac{1}{r_2}=\frac{1}{r_1}+\frac{1}{r_3}.
\]
Finally, observing that each bubble is a  triangle or trapezoid to which we add or subtract circular segments, we can compute the areas of the finite bubbles. To match the numerical values with those from Figure~\ref{fig:(4,2)-cluster}, we enforce areas of $0.18^2=0.0324$.
\begin{align*}
0.0324&=(j+h)k+r_1^2\Big(\frac{\pi}{3}+\theta-\sin\big(\frac{\pi}{3}+\theta\big)\Big)-r_3^2\Big(\theta-\frac{\sin(2\theta)}{2}\Big)\\
0.0324&=h\ell+r_2^2\Big(\frac{\pi}{2}-\theta-\sin\big(\frac{\pi}{2}-\theta\big)\Big)+r_3^2\Big(\theta-\frac{\sin(2\theta)}{2}\Big)
\, .
\end{align*}

Numerically solving this system of 8 equations with 8 unknowns, we obtain the following parameter values:
$h=0.06615$, $j=0.06846$, $k=0.1909$, $l=0.2354$, $\theta=0.02422\,{\rm rad}$, $r_1= 0.1870$, $r_2=0.1750$, $r_3=2.731$.
\newline

One can then compute the total cluster perimeter on the domain $[0,1]^2$:
\[
p=1-2k-2\ell+ 2j+4r_1\big(\frac{\pi}{3}+\theta\big)+4r_2\big(\frac{\pi}{2}-\theta\big)+4r_3\theta=2.4333.
\]

\medskip

\paragraph{Quadruple bubble cluster:}
In the second configuration (Figure~\ref{fig:(4,2)-cluster} (d)), the two central bubbles are stacked on top of each other. By symmetry with respect to the vertical and horizontal axes, points $A$, $B$, $C$ and $D$ have coordinates $(-j-k,h)$, $(j+k,h)$, $(j+k+\ell,0)$ and $(j,0)$, respectively.
The central interface, which goes through the origin $O$ and ends at $D$, is straight, but the arc $\frownarc{BD}$ is slightly curved towards $C$, with central angle $\theta>0$. We again denote by $r_1,r_2,r_3>0$ the curvature radii of the arcs $\frownarc{AB}$, $\frownarc{BC}$ and $\frownarc{BD}$, counted positively by choice of orientation, and report their central angles in the following figure:

\tikzmath{
\h=0.536287705489806;
\j=0.451159257933814;
\k=0.269372224055432;
\l=1.06768433184981;
\thet=6.66011177551; 
\r1=0.898203829649562;
\r2=1.08724973186761;
\r3=5.16579233662821;
}

\begin{tikzpicture}[scale=2.3]
\draw (-\j,0)--(\j,0);
\draw (\j,0) arc (-30:-30+\thet:\r3);
\draw (\j+\k,\h) arc (30+\thet:150-\thet:\r1);
\draw (-\j-\k,\h) arc (210-\thet:210:\r3);
\draw (\j+\k+\l,0) arc (30:90+\thet:\r2);
\draw (\j+\k,-\h) arc (-90-\thet:-30:\r2);
\draw(\j+\k+\l,0)--(3,0);
\draw (-\j,0) arc (150:150+\thet:\r3);
\draw (-\j-\k,-\h) arc (210+\thet:330-\thet:\r1);
\draw (\j+\k,-\h) arc (30-\thet:30:\r3);
\draw (-\j-\k-\l,0) arc (210:270+\thet:\r2);
\draw (-\j-\k,\h) arc (90-\thet:150:\r2);
\draw(-\j-\k-\l,0)--(-3,0);

\draw[ultra thin, <->] (\j+\k+0.05,0) -- node[right] {\tiny $h$} (\j+\k+0.05,\h);
\draw[ultra thin, <->] (0,-0.05) -- node[below] {\tiny $j$} (\j,-0.05);
\draw[ultra thin, <->] (\j,-0.05) -- node[below] {\tiny $k$} (\j+\k,-0.05);
\draw[ultra thin, <->] (\j+\k,-0.05) -- node[below] {\tiny $\ell$} (\j+\k+\l,-0.05);
\node at (0,0.8) {\tiny $r_1$};
\node at (0,1) {\tiny $\frac{2\pi}{3}-2\theta$} ;
\node at (1.3,0.35) {\tiny $r_2$};
\node at (1.5, 0.55) {\tiny $\frac{\pi}{3}+\theta$};
\node at (0.5,0.3) {\tiny $r_3$};
\node at (0.65,0.2) {\tiny $\theta$};
\node at (0,0) {\tiny $\bullet$};
\node at (0,.1) {\tiny $O$};
\node at (-\j-\k,\h) {\tiny $\bullet$};
\node at (-\j-\k-.1,\h+.1) {\tiny $A$};
\node at (\j+\k,\h) {\tiny $\bullet$};
\node at (\j+\k+.1,\h+.1) {\tiny $B$};
\node at (\j+\k+\l,0) {\tiny $\bullet$};
\node at (\j+\k+\l+.1,.1) {\tiny $C$};
\node at (\j,0) {\tiny $\bullet$};
\node at (\j-.1,.1) {\tiny $D$};
\end{tikzpicture}

As before, we can write an equation for $j+k$ as functions of $r_1$
\[
j+k=r_1\cos\big(\frac{\pi}{6}+\theta\big),
\]
two equations for $\ell$ and $h$ as functions of $r_2$,
\[
\ell=r_2\Big(\cos\big(\frac{\pi}{6}\big)-\cos\big(\frac{\pi}{2}+\theta\big)\Big),\quad h=r_2\Big(\sin\big(\frac{\pi}{2}+\theta\big)-\sin\big(\frac{\pi}{6}\big)\Big),
\]
and two equations on $k$ and $h$ as functions of $r_3$
\[
k=r_3\Big(\cos\big(-\frac{\pi}{6}+\theta\big)-\cos\big(-\frac{\pi}{6}\big)\Big),\quad h=r_3\Big(\sin\big(-\frac{\pi}{6}+\theta\big)-\sin\big(-\frac{\pi}{6}\big)\Big).
\]
The pressure equilibrium now writes
\[
\frac{1}{r_1}=\frac{1}{r_2}+\frac{1}{r_3},
\]
and the area constraints are given by
\begin{align*}
0.0324&=h(2j+k)+r_1^2\Big(\frac{\pi}{3}-\theta-\frac{1}{2}\sin\big(\frac{2\pi}{3}-2\theta\big)\Big)+r_3^2\Big(\theta-\sin(\theta)\Big)\\
0.0324&=h(\ell+k)+r_2^2\Big(\frac{\pi}{3}+\theta-\sin\big(\frac{\pi}{3}+\theta\big)\Big)-r_3^2\Big(\theta-\sin(\theta)\Big)
\end{align*}

We again have $8$ equations and $8$ unknowns, with numerical solution
$h=0.09653$, $j=0.08121$, $k=0.04849$, $l=0.1922$, $\theta=0.1162\,{\rm rad}$, $r_1=0.1617$, $r_2=0.1957$, $r_3=0.9298$,
and perimeter
\[
p = 1 - 2k -2\ell +4r_1\big(\frac{\pi}{3}-\theta\big)+4r_2\big(\frac{\pi}{3}+\theta\big)+4r_3\theta =2.4638.
\]

Comparing this to the perimeter of $2.4333$ from the $4-$caterpillar, we conclude that the quadruple bubble cluster cannot be minimizing.
However, we cannot prove that the first configuration is globally optimal, as other local minimizers could in principle exist.

Note that the perimeter values computed here for the two configurations, namely 2.4333 and 2.4638, differ significantly from the numerical values of 2.3455 and 2.3582 obtained in Section~\ref{subsec:conj-num}. The gap of about 5\% between the two different methods could be due to errors of the same order of magnitude in the computation of the discrete total variation, see Section~\ref{subsec:discrete_TV}, or to the fact that the constraints are not exactly enforced in the ADMM iteration. However, this bias seems to affect both configurations equally, and the two methods agree that the 4-caterpillar has an approximately 1\% smaller perimeter than the quadruple bubble cluster.

\section{Alternative energy models for isoperimetric partitions}
\label{sec:generalizations}

Our numerical approach can be readily extended to more general partitioning problems, including those involving anisotropic or weighted perimeters, as well as nonlocal interaction terms. 
In this section, we detail the necessary modifications to the ADMM formulation introduced in Section~\ref{sec:numerical-method}, and present numerical results for the modified models. 

\subsection{\texorpdfstring{$\ell^1$}{l1} perimeter}
In the following, we consider the double bubble problem with respect to the $\ell^1$ norm, which leads to different minimizing configurations compared to the $\ell^2$ setting considered in Section~\ref{sec:numerical-method}, Figure~\ref{fig:double-bubble}. 
In particular, the $\ell^1$ norm results in rectangular, axis-aligned minimizers in contrast to the curved interfaces observed in the previously. 

To implement our numerical approach, we replace the TV term in the energy \eqref{eq:energy} with one defined via the $\ell^1$ norm on $\R^2$, namely 
\[\Vert p_i\Vert_{L^1} = \int_{\mathbb{T}^2}|p_i|_1\dx x \,,\]
where $|p|_1 = |p_1| + |p_2|$, $p = (p_1,p_2)$. 

The ADMM scheme described in Section~\ref{subsec:ADMM} remains unchanged except for the $p$-subproblem. In the $\ell^1$ perimeter case, the $p$ update is 
\[p_{i}^{k+1} =\arg\min_{p_i}\left(\int_{\mathbb{T}^2}|p_i|_1\dx x - \langle\lambda_i^k, p_i\rangle_{L^2}+\frac{1}{2\tau_\lambda}\Vert p_i - \nabla\chi_i^{k+1}\Vert^2_{L^2}\right)\,,\]
which gives a different closed-form expression than the isotropic shrinkage operator. 

As in the isotropic case, we derive the update from the first-order optimality condition, now written using the subdifferential of the $\ell^1$ norm. The corresponding optimality condition is 
\[0\in\partial\Vert p_i\Vert_{L^1} - \lambda^k_i + \frac{1}{\tau_\lambda}(p_i -\nabla\chi_i^{k+1})\,.\]
Defining $z_i = \nabla\chi_i^{k+1} + \tau_\lambda\lambda_i^k$, we obtain the pointwise inclusion 
\[\frac{z_i-p_i}{\tau_\lambda}\in \partial|p_i|_1\,.\]
Since $|p_i|_1 = |p_{i,1}| + |p_{i,2}|$, the subdifferential satisfies $\partial|p_{i_1}|_1 = (\partial|p_{i,1}|, \partial|p_{i,2}|)$, where
\[\partial|p_{i,j}|  = \begin{cases}
    \{\text{sign}(p_{i,j})\}, &p_{i,j}\neq 0\,, \\
    [-1,1], &p_{i,j} = 0\,.
\end{cases}\]
Hence, for each $i,j$, 
\[\frac{z_{i,j} - p_{i,j}}{\tau_\lambda}\in\partial|p_{i,j}|\,.\]
We consider the cases $p_{i,j} =  0$ and $p_{i,j}\neq 0$ separately. If $p_{i,j} = 0$, then 
\[\frac{z_{i,j}}{\tau_\lambda}\in [-1,1]\implies |z_{i,j}|\leq \tau_\lambda\,.\]
If $p_{i,j}\neq 0$, then 
\[\frac{z_{i,j} -p_{i,j}}{\tau_\lambda} = \text{sign}(p_{i,j}) \implies p_{i,j} = z_{i,j} -  \tau_\lambda\text{sign}(p_{i,j})\,.\]
Since $\text{sign}(p_{i,j}) = \pm 1$, it follows that 
\[p_{i,j} = \begin{cases}
    z_{i,j} -\tau_\lambda, & z_{i,j} > \tau_\lambda\,,\\
    0, &|z_{i,j}| \leq \tau_\lambda\,,\\
    z_{i,j} + \tau_\lambda,  &z_{i,j} < -\tau_\lambda\,.
    
\end{cases}\]
Equivalently, the update for each $p_i$ can be written as 
\[p_{i,j}^{k+1} = \text{sign}(z_{i,j})\max(|z_{i,j}| - \tau_\lambda,0)\,.\]
The numerical implementation still follows \autoref{alg:admm}, with the isotropic shrinkage step replaced by the coordinate-wise shrinkage derived above. 

\begin{figure}[ht]
    \centering
    \begin{subfigure}{0.3\linewidth}
        \centering
        \includegraphics[width=\linewidth]{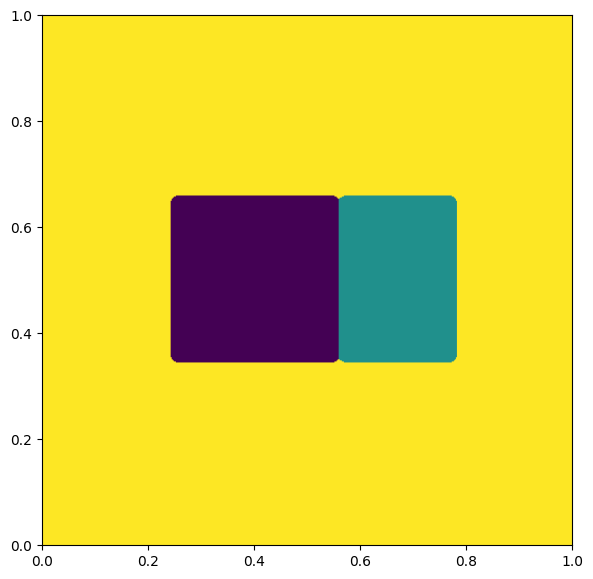}
        \caption{Type I, $r = 0.70$}
    \end{subfigure}
    \begin{subfigure}{0.3\linewidth}
        \centering
        \includegraphics[width=\linewidth]{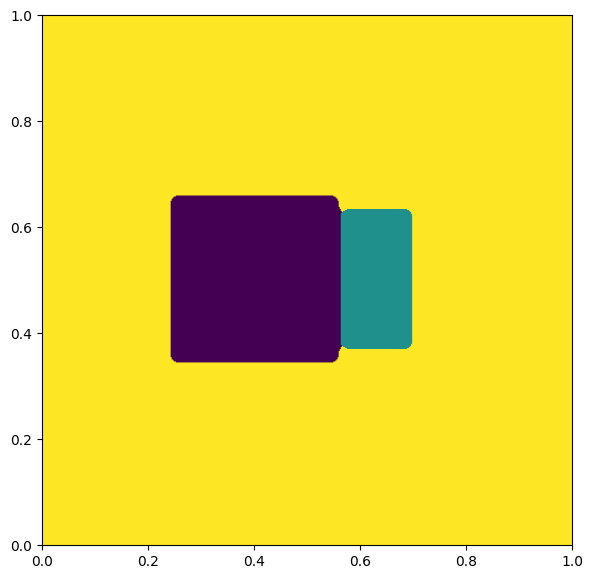}
        \caption{Type II, $r =0.35$}
    \end{subfigure}
    \begin{subfigure}{0.3\linewidth}
        \centering
        \includegraphics[width=\linewidth]{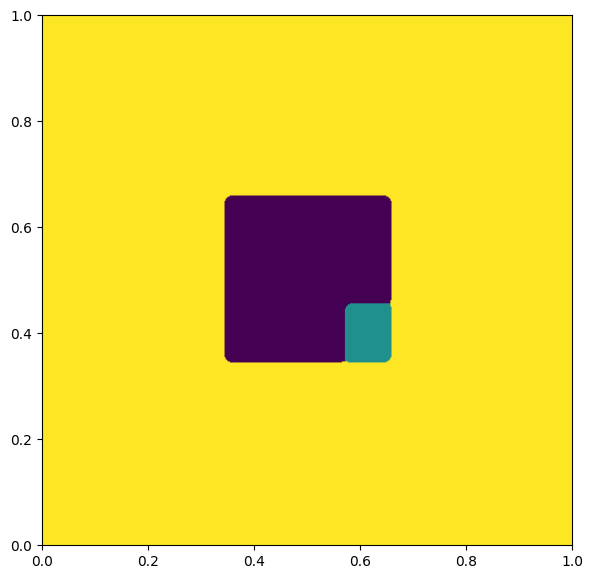}
        \caption{Type III, $r = 0.10$}
    \end{subfigure}
  
      \caption{Numerical minimizers for three representative volume ratios $r = 0.70, 0.35,$ and $0.10$, obtained after 10,000 iterations on a $512\times 512$ grid.}
    \label{fig:l_1_types}
\end{figure}

The $\ell^1$ double bubble problem has been characterized in \cite{FGS}, where the minimizers are classified into three geometric types depending on the volume ratio $r = V_1/V_2$ (see also \cite{MFG}). 
In our formulation, the energy assigns equal weight to the interfaces between each pair of phases, which corresponds to the classical case of $\eta = 1$ in the interaction $\eta$-term. 
Using the numerical scheme described above, we reproduce the same minimizers. Figure~\ref{fig:l_1_types} shows the numerical minimizers for three different volume ratios corresponding to the three geometric types for $\eta =1$, consistent with the expected geometric configurations. 

\subsection{Weighted perimeter}

In Section~\ref{sec:formulation}, we consider the local isoperimetric partition problem with identical surface tensions equal to one. In this section, we extend the formulation to the case of unequal surface tensions, which can result in minimizers with different geometries. 

Let $\sigma_{ij}>0$ denote the surface tension coefficient along the interface separating $\Omega_i$ and~$\Omega_j$, not to be confused with the Lagrange multiplier of the disjointness constraints from Section~\ref{sec:formulation}. The surface tension coefficients satisfy the triangle inequalities
\[
\sigma_{ij} \leq \sigma_{ik} + \sigma_{kj},
\]
for all distinct $i,j,k$. 
The weighted perimeter is 
\begin{align}\label{eq:weighted_perimeter_def}
\mathcal{P}_{\sigma}(\Omega_1,...,\Omega_{N+M}) 
\ = \
\sum_{1\leq i<j\leq N+M}\sigma_{ij}\,\mathcal{H}^1(\partial^*\Omega_i\cap \partial^*\Omega_j)
\, .
\end{align}
In order to find a discretization of \eqref{eq:weighted_perimeter_def}, we need to distinguish the boundary of a set $\Omega_i$ according to which other set it neighbors.
To this end, we define
\begin{align*}
j(x,i) := \underset{k\in\{1,...,N+M\}\setminus\{i\}}{\mathrm{argmax}} \chi_k(x)
\end{align*}
and introduce the weight functions
\begin{align*}
\sigma_i(x)
\ := \
\sigma_{i,j(x,i)}
\, .
\end{align*}
If $x$ is a regular point in the boundary of the $i-$th volume, then $j(x,i)$ is the index such that $x\in\partial\Omega_i\cap\partial\Omega_{j(x,i)}$ and thus $\sigma_{i,j(x,i)}$ is the correct weight to attribute to this boundary point according to \eqref{eq:weighted_perimeter_def}.
We can then express the weighted perimeter in terms of the characteristic functions $\chi_i$ as
\begin{align*}
\sum_{i=1}^{N+M} \int_{\mathbb{T}^2} |\sigma_{i}\nabla\chi_i|_2 \dx x
\, .
\end{align*}
This means that in the energy \eqref{eq:energy} we need to replace the sum of the $L^1-$norms of $p_i$ by
\begin{align*}
\sum_{i=1}^{N+M} \Vert \sigma_i p_i \Vert_{L^1}
\, .
\end{align*}
Consequently, the ADMM scheme described in Section~\ref{subsec:ADMM} is unchanged, except for the $p$-subproblem. 
After introducing the weighted TV term, the $p$-subproblem becomes 
\[
p_i^{k+1} = \arg\min_{p_i} \left(\Vert\sigma_i p_i\Vert_{L^1} - \langle\lambda_i^k, p_i\rangle_{L^2} + \frac{1}{2\tau_\lambda}\Vert p_i - \nabla\chi_i^{k+1}\Vert^2_{L^2}\right).
\]
In this case, the only modification in the optimality condition of the $p$-subproblem is the presence of the factor $\sigma_i$. 
Therefore, the same derivation carried out in Section~\ref{subsec:ADMM} yields the update 
\[
p_i^{k+1} 
\ = \
\max\left(1 - \frac{\sigma_i\tau_\lambda}{|z_i|_2},0\right)z_i,
\]
where $z_i = \nabla\chi_i^{k+1} + \tau_\lambda\lambda_i^k$. 
Aside from this modification, all remaining steps in the numerical implementation follow directly from \autoref{alg:admm}.

We now apply the formulation described above to carry out a numerical simulation of the $(1,2)-$case. We choose surface tensions such that $\sigma_{12}\ll\sigma_{13}=\sigma_{23}$, so that the interface between $\Omega_1$ and $\Omega_2$ is energetically less costly than the other two interfaces. In particular, we take
\[\sigma_{12} = 0.1, \quad \sigma_{13} = \sigma_{23} = 3,\]
which satisfy the triangle inequalities. 

For the chosen surface tensions, we can calculate the expected angles at the triple junction using Young's angle condition, 
\begin{equation}\label{eq:young-condition}
    \frac{\sin\theta_{12}}{\sigma_{12}} = \frac{\sin\theta_{13}}{\sigma_{13}} = \frac{\sin\theta_{23}}{\sigma_{23}}.
\end{equation}
Here, $\theta_{ij}$ denotes the angle opposite the interface separating $\Omega_i$ and $\Omega_j$. Since $\sigma_{13} = \sigma_{23}$, we have $\theta_{13} = \theta_{23}:=\theta$. At the triple junction we expect the angles to sum to $2\pi$, therefore $\theta_{12} = 2\pi -2\theta$. Substituting these angles and surface tensions into \eqref{eq:young-condition} gives
\[\frac{\sin(2\pi -2\theta)}{0.1} = \frac{\sin\theta}{3}.\]
Since $\sin(2\pi-2\theta) = -\sin(2\theta) = -2\sin\theta\cos\theta$, we get
\[\frac{-2\sin\theta\cos\theta}{0.1} = \frac{\sin\theta}{3}.\]
Assuming that $\sin\theta\neq 0$, we obtain 
\[\cos\theta = -\frac{1}{60}.\]
Hence we expect our angles to be $\theta_{13} = \theta_{23}\approx 91^\circ$ and $\theta_{12}\approx 178^\circ$. 

In the numerical implementation, these surface tensions are introduced into the computation through the weight functions 
\[\sigma_{i}(x) = \sigma_{i,j(x,i)}\]
defined above. For example, fix $i =1$, so that we are defining the weight function $\sigma_1(x)$ associated with $\Omega_1$. In order to define $\sigma_1(x)$ throughout the computational domain and assign the correct surface tension on each interface of $\Omega_1$, we use the formulation described above and compare $\chi_2(x)$ and $\chi_3(x)$. Fix a grid point $x$. If $\chi_2(x)>\chi_3(x)$, then $j(x,1) =2$, and hence 
\[\sigma_1(x) = \sigma_{1,j(x,1)} = \sigma_{12} = 0.1.\]
This ensures that on the $\Omega_1$, $\Omega_2$ interface, the weight $\sigma_1(x)$ is given by the prescribed surface tension $\sigma_{12}$. If instead we have $\chi_3(x)>\chi_2(x)$, then $j(x,1) =3$, so that 
\[ \sigma_1(x) = \sigma_{1,j(x,1)} = \sigma_{13} = 3.\]
Thus, on the $\Omega_1$, $\Omega_3$ interface, the weight $\sigma_1(x)$ is given by $\sigma_{13}$. 

\begin{figure}[ht]
    \centering
    \begin{subfigure}{0.3\linewidth}
        \centering
        \includegraphics[width=\linewidth]{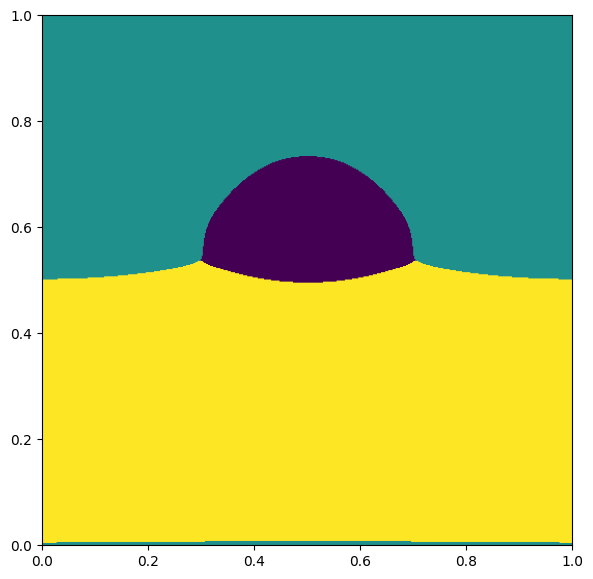}
    \end{subfigure}
      \caption{Numerically obtained minimizer for the $(1,2)-$case with unequal surface tensions ($\sigma_{12} = 0.1$ and $\sigma_{13} = \sigma_{23} = 3$), where $\Omega_1, \Omega_2$, and $\Omega_3$ are shown in purple, teal, and yellow respectively.}
    \label{fig:weighted-perimeter}
\end{figure}

We now turn to the numerical simulation. Note that we scale all surface tension coefficients by a common factor of $7\times 10^3$. Since this scaling preserves the ratios between the coefficients, it does not affect the angles predicted by Young's condition. The resulting numerical minimizer for the coefficients $\sigma_{ij}$ chosen above is shown in Figure~\ref{fig:weighted-perimeter}. In the figure, the angle opposite the $\Omega_{1}$, $\Omega_{2}$ interface (the interface separating the purple and teal regions) is nearly $180^\circ$, while the other two angles are close to $90^\circ$ as expected by Young's condition. 
\subsection{Nonlocal interaction energy}
\label{subsec:nonlocal}

In this section, we consider the isoperimetric partition problem with an additional nonlocal interaction term. 
We modify the energy \eqref{eq:energy} by adding the term 
\begin{equation}\label{eq:nonlocal-energy}
\sum_{i=1}^{N+M}\int_{\mathbb{T}^2}\!\!\int_{\mathbb{T}^2}W_i(x-y)\chi_i(x)\chi_i(y)\dx x\dx y,
\end{equation}
where the $W_i$ are integrable convolution kernels with known Fourier transform.
Note that $W_i$ could be different for each $i=1,...,N+M$ and potentially zero.
The energy \eqref{eq:nonlocal-energy} can equivalently be written as 
\[
\sum_{i=1}^{N+M}\int_{\mathbb{T}^2} (W_i*\chi_i)(x)\chi_i(x)\dx x.
\]
The nonlocal interaction therefore contributes the convolution term $(W_i * \chi_i)(x)$ to the optimality condition for the $\chi$-subproblem, while leaving the overall computational complexity of the numerical scheme unchanged. 
Since the $\chi$-subproblem is performed in Fourier space on $\mathbb{T}^2$, the convolution reduces to multiplication by the Fourier symbol $\widehat{W_i}$. 
In the discrete setting on $\mathbb{T}^2$, $\widehat{W_i}$ is evaluated at the discrete wavenumbers $q = (q_x,q_y)$ on the Fourier grid, with the zero mode $q = 0$ set to zero and the discrete equation \eqref{eq:chi-fft} for the update of the $\chi_i$-function in the nonlocal case becomes
\[
\widehat{\chi}_i^{k+1}(q) = \frac{\widehat{f}_i^k(q)}{\lambda(q) +\widehat{W_i}(q)},
\]
where the zero mode is, as before, fixed by the prescribed volume. 
As the nonlocal term depends only on the $\chi_i$, this is the only modification necessary, the numerical implementation otherwise follows \autoref{alg:admm}.

We consider two illustrative examples:

\paragraph{Anisotropic nonlocal interaction:}
In the $(1,1)-$case, we define
\[
W_1(x_1,x_2) =-\frac{1}{2}\log(x_1^2+x_2^2)+\alpha\frac{x_1^2}{x_1^2+x_2^2}, 
\quad x = (x_1,x_2)\in\mathbb{R}^2
\, ,
\]
and take $W_2=0$.
This potential has been considered in \cite{Carrillo} together with a confining quadratic potential instead of a perimeter as we do in this article.
The energy is clearly anisotropic for $\alpha\neq 0$ and $\alpha$ controls the strength of the anisotropy. 
The Fourier symbol $\widehat{W_1}$ is given by 
\[
\widehat{W_1}(\xi) 
\ = \
\frac{1}{2\pi}\frac{(1-\alpha)\xi_1^2 + (1+\alpha)\xi_2^2}{|\xi|^4},
\quad \xi \in \mathbb{R}^2\backslash\{0\}
\, ,
\]
see \cite{Carrillo}.  
We now present numerical results for this anisotropic nonlocal model.

\begin{figure}[ht]
    \centering
    \begin{subfigure}{0.3\linewidth}
        \centering
        \includegraphics[width=\linewidth]{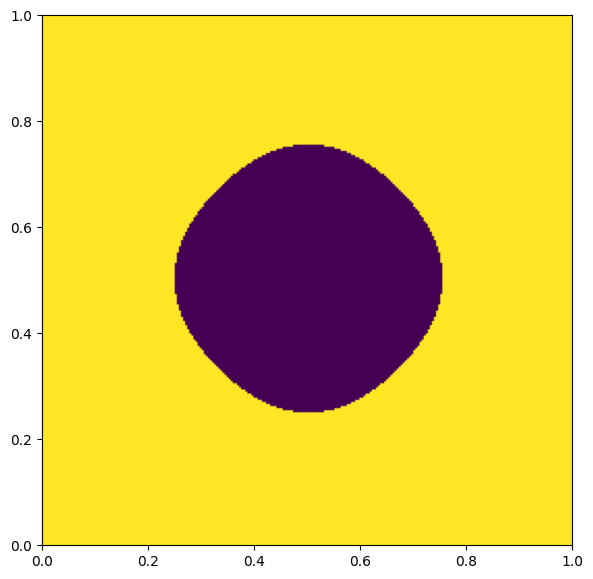}
        \caption{$\alpha = 0$}
    \label{fig:nonlocal_0}
    \end{subfigure}
    \begin{subfigure}{0.3\linewidth}
        \centering
        \includegraphics[width=\linewidth]{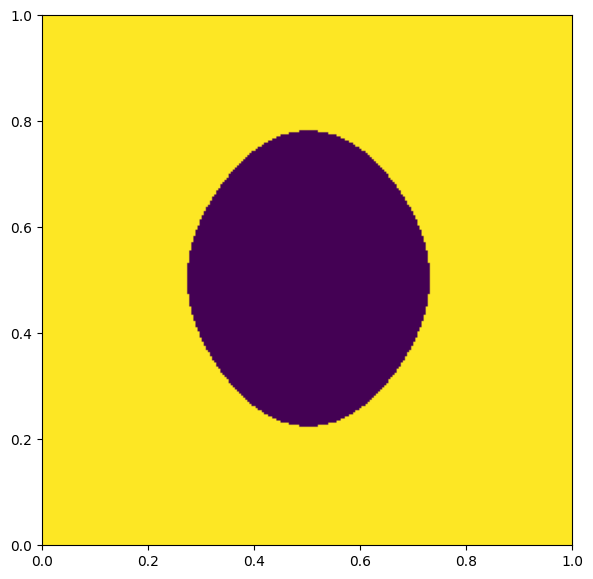}
        \caption{$\alpha = 0.75$}
    \end{subfigure}
      \caption[Numerical minimizers for the $(1,1)$-cluster with a nonlocal term]{Numerical results for the $(1,1)$-cluster configuration of the nonlocal model for two values of $\alpha$: (a) $\alpha = 0$, (b) $\alpha = 0.75$, computed under the same imposed volume constraint. Results are shown after 75,000 iterations on a $256\times 256$ grid.}
    \label{fig:nonlocal}
\end{figure}

The numerical results shown in Figure~\ref{fig:nonlocal} indicate that the minimizers are approximately radially symmetric for $\alpha=0$ and elliptic for $\alpha = 0.75$. 
We point out that, although the model considered in \cite{Carrillo} does not include the perimeter but a different confining term, the authors show that, when $\alpha = 0$, the minimizer is radially symmetric, whereas for $0 <\alpha <1$ the minimizer is given by the characteristic function of an ellipse. 

\paragraph{Yukawa potential:}
Again in the $(1,1)-$case, we define for $w,\alpha>0$
\[
W_1(x) =\frac{w}{|x|}e^{-\alpha|x|}, \quad x\in\mathbb{R}^2\setminus\{0\}
\, ,
\]
and take again $W_2=0$.
The Fourier symbol $\widehat{W_1}$ is given by 
\[
\widehat{W_1}(\xi) 
\ = \
\frac{w}{\sqrt{\alpha^2 + |\xi|^2}},
\quad \xi \in \mathbb{R}^2
\, .
\]
In \cite{MNS}, it has been shown that for large values of $\alpha$ and $w$, minimizers are not spherical, but of annular shape. 

We next present numerical results for the Yukawa potential. In the following simulations, we vary the volume of the finite phase and examine the corresponding numerical minimizers. 
\begin{figure}[ht]
    \centering
    \begin{subfigure}{0.3\linewidth}
        \centering
        \includegraphics[width=\linewidth]{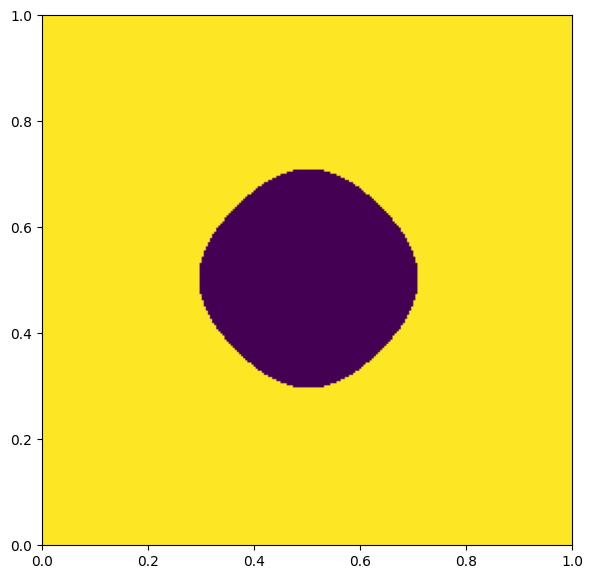}
    \end{subfigure}
    \begin{subfigure}{0.3\linewidth}
        \centering
        \includegraphics[width=\linewidth]{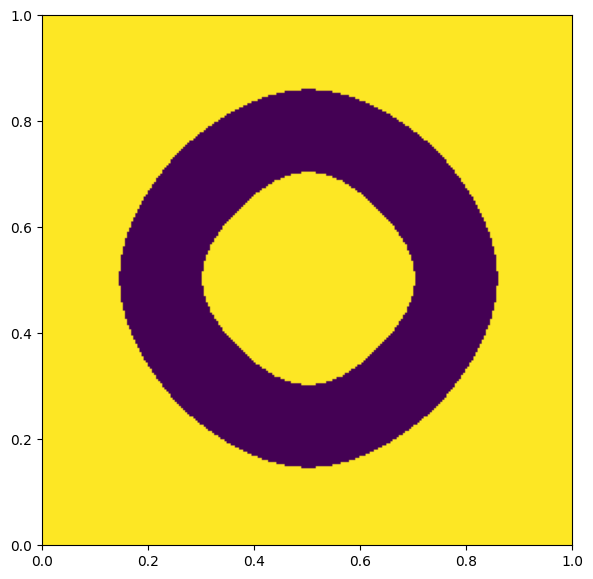}
    \end{subfigure}
    \begin{subfigure}{0.3\linewidth}
        \centering
        \includegraphics[width=\linewidth]{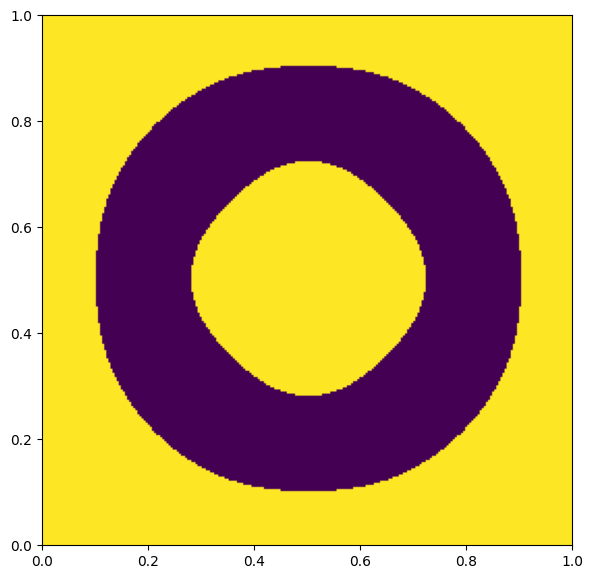}
    \end{subfigure}
    \label{fig:yukawa}
    \caption{Numerical results for simulations with volumes $0.23,0.3,0.35$ (from left to right). Results are shown after 10,000 iterations on a $256\times 256$ grid.}
\end{figure}

\paragraph{Acknowledgements.}
LB is supported by an NSERC Discovery Grant. MD was supported by the National Science Foundation under Grant No. DMS-1929284 while at ICERM.
We acknowledge the support of the Digital Research Alliance of Canada (alliancecan.ca) and Compute Ontario.
Part of this article forms the Master thesis of TH at McMaster University.

\paragraph{Disclosure statement.}
The authors report there are no competing interests to declare.

\paragraph{Data availability statement.} The code used for the disk benchmark is provided in Appendix~\ref{sec-AppendixB}. 

\paragraph{AI statement.}
An LLM (OpenAI ChatGPT 5.2) was used exclusively to assist with debugging the Python code during the development of this work. 
No AI tools were used for writing the code or the manuscript. 
All research, analysis, interpretations, and written content are the authors' own.

\appendix
\section{Additional derivations}
\label{sec-appendixA}
We derive the Fourier symbol of the discrete Laplacian, which provides an efficient way to solve the Poisson equation using the FFT. For clarity, we begin in one dimension and then generalize to higher dimensions. 

Let $x=\{x_m\}_{m=0}^{N-1}$ be a discrete function defined on a one-dimensional periodic grid of length $L$ with uniform spacing $h = L/N$,  i.e., $x_{m+N} = x_m$. The discrete Fourier transform (DFT) of $x$ is 
\[\widehat{x}_k = \sum_{m=0}^{N-1} x_m e^{-2\pi i\frac{km}{N}}, \quad k =0,...,N-1.\]
We define the forward and backward shifts of $x$ by $(S^+x)_m =x_{m+1}$ and $(S^-x)_m = x_{m-1}$, respectively, with periodic indexing. Using the periodicity $x_{m+N} = x_m$ and a shift of indices, their DFTs are computed as
\[\widehat{(S^+x)}_k =\sum_{m=0}^{N-1}x_{m+1} e^{-2\pi i\frac{km}{N}}=\sum_{m=0}^{N-1}x_m e^{-2\pi i \frac{k(m-1)}{N}} = e^{2\pi i \frac{k}{N}}\widehat{x}_k,\]
and similarly,
\[\widehat{(S^-x)}_k = \sum_{m=0}^{N-1}x_{m-1}e^{-2\pi i\frac{km}{N}} = e^{-2\pi i \frac{k}{N}}\widehat{x}_k.\]
The discrete Laplacian is given by the second-order central difference approximation 
\[(\Delta _h x)_m = \frac{x_{m+1} - 2x_m + x_{m-1}}{h^2} = \frac{(S^+ x)_m - 2x_m + (S^-x)_m}{h^2}.\]
Taking the DFT and using linearity together with the shift identities above, we obtain 
\begin{align*}
    \widehat{(\Delta_h x)}_k = \left(\frac{e^{2\pi i \frac{k}{N}} -2 + e^{-2\pi i\frac{k}{N}}}{h^2}\right)\widehat{x}_k.
\end{align*}
Since $e^{i\theta} + e^{-i\theta} = 2\cos\theta$, we have
\[e^{2\pi i \frac{k}{N} } - 2+ e^{-2\pi i\frac{k}{N}} = 2\cos\left(\frac{2\pi k}{N}\right) -2.\]
Using the trigonometric identity $\cos\theta = 1 - 2\sin^2\left(\frac{\theta}{2}\right)$, we see that $2\cos\theta -2 = -4\sin^2\left(\frac{\theta}{2}\right)$, and so it follows that 
\[\widehat{(\Delta_h x)}_k = \left(-\frac{4\sin^2\left(\frac{\pi k}{N}\right)}{h^2}\right)\widehat{x}_k.\]
Thus, the discrete Laplacian is diagonalized by the DFT, and we define its Fourier symbol by 
\[\lambda_k = -\frac{4\sin^2\left(\frac{\pi k}{N}\right)}{h^2},\]
so that $\widehat{(\Delta_h x)}_k = \lambda_k \widehat{x}_k$. 

In $d$ dimensions, the discrete Laplacian is obtained by summing the second differences in each coordinate direction. By applying the one-dimensional result in each coordinate direction, its Fourier symbol is 
\[\lambda_{\mathbf{k}} = -\frac{4}{h^2}\sum_{j=1}^d \sin^2\left(\frac{\pi k_j}{N_j}\right),\]
where $\mathbf{k} = (k_1,\dots,k_d)$ with $k_j = 0, \dots, N_{j-1}$, and $N_j$ is the number of grid points in the $j$-th coordinate direction (allowing for different grid sizes in each direction). 

\section{Implementation and code (Python)}
\label{sec-AppendixB}
This appendix provides the Python implementation used to generate the numerical results for the $(1,1)$-cluster. The code follows the ADMM iteration scheme described in \autoref{alg:admm} and includes the grid construction, initialization routine, FFT-based Poisson solver, and iterative update steps. 

\begin{lstlisting}
import numpy as np
import matplotlib.pyplot as plt

name = "finite_1_infinite_1"
def finite_difference_gradient(f, hx,hy):
  df_dx = np.zeros_like(f)
  df_dy = np.zeros_like(f)

  p, Ny, Nx = f.shape

  # Slice the array
  for i in range(f.shape[0]):
    # Interior
    df_dx[i,:,1:-1] = (f[i,:,2:] - f[i,:,:-2])/(2*hx)
    df_dy[i,1:-1,:] = (f[i,2:,:] - f[i,:-2,:])/(2*hy)

    # Periodic boundaries
    df_dx[i,:,0] = (f[i,:,1] - f[i,:,-1])/(2*hx)
    df_dx[i,:,-1] = (f[i,:,0] - f[i,:,-2])/(2*hx)
    df_dy[i,0,:] = (f[i,1,:] - f[i,-1,:])/(2*hy)
    df_dy[i,-1,:] = (f[i,0,:] - f[i,-2,:])/(2*hy)
  return np.stack((df_dx, df_dy), axis=-1)

def calculate_divergence(p, hx, hy):
  dp_x_dx = (np.roll(p[...,0], -1, axis=2) - np.roll(p[...,0], 1, axis=2))/(2*hx)
  dp_y_dy = (np.roll(p[...,1], -1, axis=1) - np.roll(p[...,1], 1, axis=1))/(2*hy)
  return dp_x_dx + dp_y_dy

def solve_poisson_fft(f, V, Nx, Ny, hx, hy):
    f_hat = np.fft.fftn(f, axes=(1, 2))
    f_hat[:, 0, 0] = V * (Nx * Ny)

    kx = np.fft.fftfreq(Nx)
    ky = np.fft.fftfreq(Ny)
    kx, ky = np.meshgrid(kx, ky, indexing="xy")
    w = -4*((np.sin(np.pi*kx)**2/hx**2) + (np.sin(np.pi*ky)**2/hy**2))
    w[0, 0] = 1.0
    chi_hat = f_hat/w[None, ...]

    return np.fft.ifftn(chi_hat, axes=(1, 2)).real

def plot_phases(result, cmap="viridis", prefix = name):
  chi = result.chi
  n_phases = chi.shape[0]
  fig, axes = plt.subplots(1, n_phases, figsize=(5*n_phases, 5))
  if n_phases == 1:
    axes = [axes]
  for i, ax in enumerate(axes):
    im = ax.imshow(chi[i], extent=(0, result.grid.Lx, 0, result.grid.Ly), origin='lower', cmap=cmap)
    fig.colorbar(im, ax=ax)
    ax.set_title(rf"$\chi_{{{i}}}$ after {getattr(result,'iterations_run', 'N/A')} iterations")
  plt.tight_layout()
  plt.savefig(f"{prefix}_phases.png", dpi = 600)

  phase_map = np.argmax(chi, axis=0)
  fig, ax = plt.subplots(figsize=(6,6))
  im = ax.imshow(phase_map, extent=(0,result.grid.Lx,0,result.grid.Ly), origin="lower", cmap="viridis")
  plt.colorbar(im, ax=ax, ticks=range(n_phases))
  ax.set_title(f"Phase map after {getattr(result,'iterations_run', 'N/A')} iterations")
  plt.savefig(f"{prefix}_phase_map.png", dpi = 600)

class Grid:
  def __init__(self, N, L):
    self.Nx = N[0]
    self.Ny = N[1]
    self.Lx = L[0]
    self.Ly = L[1]
    self.hx = self.Lx/self.Nx
    self.hy = self.Ly/self.Ny

    self.x = np.linspace(0, self.Lx - self.hx, self.Nx)
    self.y = np.linspace(0, self.Ly - self.hy, self.Ny)
    self.X, self.Y = np.meshgrid(self.x, self.y)
    self.XY = np.stack((self.X, self.Y), axis=-1)

  def far_field_mask(self, radius, centre = (0.5,0.5)):
    X_n = self.X/self.Lx
    Y_n = self.Y/self.Ly
    d = np.sqrt((X_n- centre[0])**2 + (Y_n - centre[1])**2)
    return d > radius

class ADMMSolver:
  def __init__(self, grid: Grid, initial_conditions, n_phases, r_chi, r_g, far_field_radius):
    self.grid = grid
    self.n_phases = n_phases
    self.far_field_mask = grid.far_field_mask(far_field_radius)
    self.chi, self.g, self.V, self.p, self.lambdas, self.mu, self.sigma, self.nu = initial_conditions(n_phases, (grid.Nx,grid.Ny), r_chi, r_g, grid.X, grid.Y, (grid.Lx, grid.Ly))

  # Update methods
  def update_chi(self, chi, V, tau_lambda, r_mu, r_sigma, r_g, r_nu, g, p, lambdas, mu, nu, sigma):
    Nx, Ny = self.grid.Nx, self.grid.Ny
    hx, hy = self.grid.hx, self.grid.hy
    chi_2d = chi.reshape(chi.shape[0],-1)
    inner_prod = r_sigma*(chi_2d@chi_2d.T)*hx*hy
    sum_2d = np.matmul(np.tril(tau_lambda*sigma - inner_prod, k=-1)+np.tril(tau_lambda*sigma - inner_prod, k=-1).T, chi_2d)
    sum_term = sum_2d.reshape(chi.shape)

    f = (
    calculate_divergence(p - tau_lambda*lambdas, hx, hy)
    + (2*chi-1) * (-mu*tau_lambda + r_mu*chi*(chi-1))
    + r_g*(chi-g)*self.far_field_mask
    + (-nu*tau_lambda + r_nu*(np.sum(chi, axis=0)-1))[None, ...]
    - sum_term
    )

    updated_chi = solve_poisson_fft(f,V, Nx, Ny, hx, hy)
    return updated_chi

  def update_p(self, chi, lambdas, tau_lambda):
    grad_chi = finite_difference_gradient(chi, self.grid.hx, self.grid.hy)
    z = grad_chi + tau_lambda*lambdas
    with np.errstate(divide="ignore", invalid="ignore"):
      clipped = np.clip((tau_lambda)/np.linalg.norm(z, axis=-1, keepdims=True), 0, 1)
    new_p = (1-clipped)*z
    return new_p

  def update_lambda(self, lambdas, chi, p, eta):
    grad_chi = finite_difference_gradient(chi, self.grid.hx, self.grid.hy)
    new_lambdas = lambdas - eta*(p - grad_chi)
    return new_lambdas

  def update_mu(self, mu, chi, eta):
    return mu - eta*chi*(chi-1)

  def update_sigma(self, sigma, chi, eta):
    chi_2d = chi.reshape(chi.shape[0], -1)
    inner_prod = chi_2d@chi_2d.T
    return sigma - eta*inner_prod*self.grid.hx*self.grid.hy

  def update_nu(self, nu, chi, eta):
    return nu - eta*(np.sum(chi, axis = 0) - 1)

  def _save_checkpoint(self, i, chi, p, g, lambdas, mu, sigma, nu,prefix=name):
    checkpoint_name = f"{prefix}_checkpoint_{i}"
    np.savez_compressed(
        f"{checkpoint_name}.npz",
        iteration=i,
        chi=chi, p=p, g=g,
        lambdas=lambdas, mu=mu, sigma=sigma, nu = nu
    )
    return checkpoint_name


  def run_ADMM(self, iterations, tau_lambda, tau_sigma, tau_mu, tau_g, tau_nu, eta):
    chi, g, V, p, lambdas, mu, sigma, nu = self.chi, self.g, self.V, self.p, self.lambdas, self.mu, self.sigma, self.nu
    r_mu = tau_lambda/tau_mu
    r_sigma = tau_lambda/tau_sigma
    r_g = tau_lambda/tau_g
    r_nu = tau_lambda/tau_nu

    for i in range(iterations):
      try:
        if i == 0:
          p = self.update_p(chi, lambdas, tau_lambda)
          lambdas = self.update_lambda(lambdas, chi, p, eta)
          mu = self.update_mu(mu, chi, eta)
          sigma = self.update_sigma(sigma, chi, eta)
          nu = self.update_nu(nu, chi, eta)
        else:
          chi = self.update_chi(chi, V, tau_lambda, r_mu, r_sigma, r_g, r_nu, g, p, lambdas, mu, nu, sigma)
          p = self.update_p(chi, lambdas, tau_lambda)
          lambdas = self.update_lambda(lambdas, chi, p, eta)
          mu = self.update_mu(mu, chi, eta)
          sigma = self.update_sigma(sigma, chi, eta)
          nu = self.update_nu(nu, chi, eta)
        if i % 1000 == 0:
            fname = self._save_checkpoint(i, chi, p, g, lambdas, mu, sigma, nu)
            print(f"Checkpoint saved at iteration {i}: {fname}.npz")
      except Exception as e:
        print(f"Error at iteration {i}: {type(e).__name__}->{e}")
        self.iterations_run = i
        break
    else:
      self.iterations_run = iterations

    # Save final state
    self.chi, self.p, self.lambdas, self.mu, self.sigma, self.nu = chi, p, lambdas, mu, sigma, nu

"""
 Initial Conditions
"""
def finite_1_infinite_1(n, N, r_chi, r_g, X, Y,L):
    Nx, Ny = N[0], N[1]
    Lx, Ly = L[0], L[1]
    hx = Lx/Nx
    hy = Ly/Ny
    chi = np.zeros((n, Ny, Nx))
    g = np.zeros_like(chi)
    V = np.zeros(n)
    p = np.zeros((n, Ny, Nx, 2))
    lambdas = np.zeros_like(p)
    mu = np.zeros_like(chi)
    sigma = np.zeros((n, n))
    nu = np.zeros((Ny, Nx))

    d = np.sqrt((X - 0.5)**2 + (Y - 0.5)**2)

    chi[0, d <= r_chi] = 1
    chi[1, d > r_chi] = 1

    g[0, d <= r_g] = 1.0
    g[1, d > r_g] = 1.0

    V[0] = np.pi*r_chi**2 
    V[1] = 1 - V[0] 
    print(V)

    return chi, g, V, p, lambdas, mu, sigma, nu


# Running the code
grid = Grid(N = (256,256), L = (1,1))

f_1_i_1 = ADMMSolver(grid=grid, initial_conditions=finite_1_infinite_1, n_phases=2, r_chi=0.25, r_g=0.5, far_field_radius=0.5)
tau = 0.001 
f_1_i_1.run_ADMM(iterations= 1000, tau_lambda=tau/2, tau_sigma=tau/5, tau_mu=tau, tau_g=0.001, tau_nu = tau/5, eta=0.001)
plot_phases(f_1_i_1)
\end{lstlisting}

\bibliographystyle{acm}

\end{document}